\documentclass[11pt,a4paper,reqno]{amsart}
\usepackage{amsmath,amssymb,mathtools}
\usepackage[T1]{fontenc}
\usepackage{lmodern}
\usepackage{indentfirst}
\usepackage{enumitem}
\usepackage{microtype}
\usepackage{xcolor}
\usepackage[hidelinks]{hyperref}
\usepackage{aliascnt}
\usepackage[nameinlink,noabbrev]{cleveref}
\usepackage{tikz}
\usetikzlibrary{calc}

\definecolor{MPBlue}{RGB}{25,45,235}
\definecolor{MPRed}{RGB}{235,35,35}

\tikzset{
  aux/.style={
    draw=black,
    fill=black!5,
    rounded corners=4pt,
    inner xsep=5pt,
    inner ysep=2.5pt,
    font=\small
  },
  root/.style={
    aux,
    fill=white,
    dashed
  },
  matchred/.style={
    draw=MPRed,
    line width=1.15pt,
    line cap=round,
    line join=round
  },
matchblue/.style={
    draw=MPBlue,
    dash pattern=on 4pt off 3.5pt,
    line width=1.15pt,
    line cap=butt,
    line join=round
},
}

\allowdisplaybreaks[2]
\setlist[enumerate]{leftmargin=2.5em,itemsep=.2em,topsep=.3em}
\setlist[itemize]{leftmargin=2em,itemsep=.2em,topsep=.3em}

\newtheorem{theorem}{Theorem}[section]
\newaliascnt{lemma}{theorem}
\newtheorem{lemma}[lemma]{Lemma}
\aliascntresetthe{lemma}
\newaliascnt{proposition}{theorem}
\newtheorem{proposition}[proposition]{Proposition}
\aliascntresetthe{proposition}
\newaliascnt{corollary}{theorem}
\newtheorem{corollary}[corollary]{Corollary}
\aliascntresetthe{corollary}
\theoremstyle{definition}
\newaliascnt{definition}{theorem}
\newtheorem{definition}[definition]{Definition}
\aliascntresetthe{definition}
\theoremstyle{remark}
\newaliascnt{remark}{theorem}
\newtheorem{remark}[remark]{Remark}
\aliascntresetthe{remark}
\crefname{theorem}{Theorem}{Theorems}
\Crefname{theorem}{Theorem}{Theorems}
\crefname{lemma}{Lemma}{Lemmas}
\Crefname{lemma}{Lemma}{Lemmas}
\crefname{proposition}{Proposition}{Propositions}
\Crefname{proposition}{Proposition}{Propositions}
\crefname{corollary}{Corollary}{Corollaries}
\Crefname{corollary}{Corollary}{Corollaries}
\crefname{definition}{Definition}{Definitions}
\Crefname{definition}{Definition}{Definitions}
\crefname{remark}{Remark}{Remarks}
\Crefname{remark}{Remark}{Remarks}
\theoremstyle{definition}
\newaliascnt{problem}{theorem}
\newtheorem{problem}[problem]{Problem}
\aliascntresetthe{problem}
\crefname{problem}{Problem}{Problems}
\Crefname{problem}{Problem}{Problems}
\theoremstyle{plain}

\newaliascnt{observation}{theorem}
\newtheorem{observation}[observation]{Observation}
\aliascntresetthe{observation}
\crefname{observation}{Observation}{Observations}
\Crefname{observation}{Observation}{Observations}

\newaliascnt{conjecture}{theorem}
\newtheorem{conjecture}[conjecture]{Conjecture}
\aliascntresetthe{conjecture}
\crefname{conjecture}{Conjecture}{Conjectures}
\Crefname{conjecture}{Conjecture}{Conjectures}

\newcommand{\eps}{\varepsilon}
\newcommand{\ab}{\mathrm{ab}}
\newcommand{\Unif}{\operatorname{Unif}}
\DeclareMathOperator{\lab}{lab}

\makeatletter
\renewcommand{\subsection}{\@startsection{subsection}{2}\z@{.3\linespacing\@plus.7\linespacing}{.3\linespacing}{\normalfont\large\bfseries}}
\makeatother

\title{A dense Hall--Paige conjecture}
\author{Wenxu Lu}
\thanks{WXL: Data Science Institute, Shandong University, Jinan 250100, China.
	\texttt{wenxulu@mail.sdu.edu.cn}}

\author{Guanghui Wang}
	\thanks{GHW: School of Mathematics,  Shandong University, Jinan 250100, China.   \texttt{ghwang@sdu.edu.cn}. The author was supported by the National Natural Science Foundation of China (No. 12231018).}

	\author{Zhiwei Zhang}
	\thanks{ZWZ: Interdisciplinary Center, Shandong University, Jinan 250100, China. \texttt{zhiweizh@mail.sdu.edu.cn}.}

\begin{document}

\begin{abstract}
We prove a dense version of the Hall--Paige theorem, resolving two problems of M\"uyesser and Pokrovskiy asymptotically. Let $G$ be a finite group of order $n$. For $X,Y,Z\subseteq G$, a \emph{complete mapping of $(X,Y,Z)$} is a bijection $\phi:X\to Y$ such that $x\mapsto x\phi(x)$ is a bijection onto $Z$. Write $\sigma(U)$ for the sum of the images of the elements of $U$ in the abelianization of $G$. For every fixed $\eps>0$ and all sufficiently large $n$, any three subsets $X,Y,Z\subseteq G$ with $|X|=|Y|=|Z|\geqslant(\rho_p+\eps)n$ admit a complete mapping if and only if $\sigma(X)+\sigma(Y)=\sigma(Z)$. Here $p$ is the least prime divisor of $n$ and $\rho_p=3k(k+1)/(2p(3k-p+1))$ with $k=\lceil 2(p-1)/3\rceil$. Examples in cyclic groups show that $\rho_p$ is asymptotically best possible. We also prove that if $G$ is sufficiently quasirandom, then the sum condition holds automatically and the sharp asymptotic density threshold is $1/2$.
\end{abstract}
\maketitle

\section{Introduction}\label{G:sec:intro-clean}

A Latin square is a classical object in combinatorial design theory, with a history going back to Euler's work on orthogonality~\cite{Euler1782}. A \emph{Latin square} of order $n$ is an $n$ by $n$ array of $n$ symbols, each occurring exactly once in every row and every column. We refer to~\cite{BoseShrikhandeParker1960,DenesKeedwell1974,MontgomerySurvey2024,Wanless2011} for classical developments and the wider history of Latin squares.

A \emph{transversal} of a Latin square of order $n$ is a set of $n$ cells using every row, column and symbol exactly once. A partition of the square into $n$ transversals is a \emph{transversal decomposition}. Two Latin squares $L=(L_{ij})$ and $M=(M_{ij})$ of order $n$ are \emph{orthogonal} if the ordered pairs $(L_{ij},M_{ij})$, $1\leqslant i,j\leqslant n$, are all distinct. A Latin square admits a transversal decomposition if and only if there exists a Latin square orthogonal to it.

For a group $G$ of order $n$, its multiplication table $L_G$ is a Latin square. A transversal of $L_G$ exists if and only if there is a bijection $\phi:G\to G$ such that $x\mapsto x\phi(x)$ is also bijective. Such a permutation $\phi$ is called a \emph{complete mapping}. Moreover, any transversal of $L_G$ yields a transversal decomposition of $L_G$. Complete mappings were introduced by Mann~\cite{Mann1942} in the construction of orthogonal Latin squares and subsequently studied by Paige~\cite{Paige1951}.

Not every group admits a complete mapping. If $G$ is abelian, written additively, and $\phi$ is a complete mapping of $G$, then $\sum_{x\in G}x=\sum_{x\in G}(x+\phi(x))=2\sum_{x\in G}x$, and hence $\sum_{x\in G}x=0$. For a general group $G$, the same argument applies in the \emph{abelianization} $G^{\ab}=G/G'$, where $G'=[G,G]$ is the commutator subgroup. Write $G^{\ab}$ additively, denote the image of $x\in G$ by $\bar x$, and put $\sigma(U)=\sum_{u\in U}\bar u$ for $U\subseteq G$. The resulting necessary condition is $\sigma(G)=\sum_{x\in G}\bar x=0$ in $G^{\ab}$.

Hall and Paige~\cite{HallPaigeOriginal} conjectured that this condition is also sufficient for the existence of a complete mapping. A \emph{Sylow $2$-subgroup} of $G$ is a subgroup whose order is the largest power of $2$ dividing $|G|$; it is trivial when $|G|$ is odd. They also proved that $\sigma(G)=0$ is equivalent to the Sylow $2$-subgroups of $G$ being trivial or noncyclic. We call a group satisfying this condition a \emph{Hall--Paige group}. The conjecture was established through the work of Wilcox~\cite{Wilcox}, Evans~\cite{Evans} and Bray (see~\cite{HallPaige}). Eberhard, Manners and Mrazovi\'c~\cite{EMM2022} subsequently obtained an asymptotic formula for the number of complete mappings, yielding an alternative existence proof for sufficiently large groups $G$ satisfying $\sigma(G)=0$.

M\"uyesser and Pokrovskiy~\cite{MP} studied the following generalisation of the Hall--Paige problem. Given three equal-sized subsets $X,Y,Z\subseteq G$, when does there exist a bijection $\phi:X\to Y$ such that $x\mapsto x\phi(x)$ is a bijection onto $Z$? We call such a bijection a complete mapping of $(X,Y,Z)$. Summing in $G^{\ab}$ gives the necessary \emph{charge condition} $\sigma(X)+\sigma(Y)=\sigma(Z)$. They showed that with high probability the charge condition suffices for every triple of equal-sized sets sufficiently close to the sampled random sets.

This leads naturally to a dense version of the problem. M\"uyesser and Pokrovskiy~\cite{MP} asked how large the sets $X,Y,Z$ must be for the charge condition to suffice for every triple of equal-sized subsets of $G$.

\begin{problem}[{\cite[Problem~7.3]{MP}}]\label{MP:prob:all-groups}
For each $n$, determine the largest $f(n)$ such that, for every group $G$ of order $n$, every triple $X,Y,Z\subseteq G$ of common size at least $n-f(n)$ satisfying the charge condition admits a complete mapping.
\end{problem}

\begin{problem}[{\cite[Problem~7.4]{MP}}]\label{MP:prob:cyclic}
For each $n$, determine the largest $g(n)$ such that every triple $X,Y,Z\subseteq \mathbb Z_n$ of common size at least $n-g(n)$ satisfying the charge condition admits a complete mapping.
\end{problem}

For sufficiently large $n$, M\"uyesser and Pokrovskiy~\cite{MP} proved that $f(n)\geqslant n/(\log n)^{c_0}$ for some absolute constant $c_0>0$. Their bound for abelian groups gives $g(n)=\Omega(n)$. We determine the sharp asymptotic thresholds in both problems, in terms of the least prime divisor of $n$.

\begin{theorem}\label{FM:thm:main}
Let $0<1/n\ll \varepsilon\ll 1$. Suppose that $G$ is a group of order $n$, and $p$ is the least prime divisor of $n$. Put $k=\lceil2(p-1)/3\rceil$ and
$\rho_p=3k(k+1)/(2p(3k-p+1))$. Then every triple $X,Y,Z\subseteq G$ of
common size $m\geqslant(\rho_p+\eps)n$ admit a complete mapping if and only if
$\sigma(X)+\sigma(Y)=\sigma(Z)$ in $G^{\ab}$.
\end{theorem}

The bound is asymptotically sharp even for cyclic groups, as the following proposition shows.

\begin{proposition}\label{APO:thm:all-orders}
For any integer $n\geqslant50$, let $p$ be the least prime divisor of $n$. There is a triple $X,Y,Z\subseteq\mathbb Z_n$ of common size $\lfloor\rho_p n\rfloor-6$ satisfying charge condition but admit no complete mapping.
\end{proposition}

In Proposition~\ref{APO:thm:all-orders}, we can replace $\lfloor\rho_p n\rfloor-6$ by $\lfloor\rho_p n\rfloor-2$ when $p\equiv1\pmod3$ and $n>p$, and by $\lfloor\rho_p n\rfloor-1$ in all other cases. We omit the more involved construction since the simpler one suffices for the asymptotic result. It would be interesting to know whether the $\eps n$ term in Theorem~\ref{FM:thm:main} can be removed.

The construction in Proposition~\ref{APO:thm:all-orders} exploits the cosets of a subgroup of index $p$ in $\mathbb Z_n$. Once the cosets of $x$ and $y$ are fixed, so is the coset of $x+y$. Can we lower the density threshold in groups where products of elements from dense subsets are nearly uniformly distributed? This leads us to quasirandom groups, introduced by Gowers~\cite{Gowers} in connection with a question of Babai and S\'os~\cite{BabaiSos1985} on product-free sets.

We measure the quasirandomness of $G$ by the least dimension $D(G)$ of a nontrivial complex representation of $G$. Large $D(G)$ rules out proper subgroups of small index, since the action on the cosets of a subgroup of index $r>1$ gives a nontrivial permutation representation of dimension $r$. By the product mixing inequality~\cite{BNP2008,Gowers}, when $D(G)$ is large and $X,Y\subseteq G$ are dense, the proportion of pairs $(x,y)\in X\times Y$ with $xy\in Z$ is close to $|Z|/|G|$ for every $Z\subseteq G$. We show that for sufficiently quasirandom groups the sharp asymptotic density threshold for complete mappings is $1/2$.

\begin{theorem}\label{Q:thm:main}
Let $0<1/n\ll 1/C\ll \eps \ll1$. If $G$ is a group of order $n$ with $D(G)\geqslant C$, then every triple $X,Y,Z\subseteq G$ of common size $m\geqslant(1/2+\eps)n$ admits a complete mapping.
\end{theorem}

Since $D(G)>1$ implies that $G^{\ab}$ is trivial, the charge condition holds automatically under the hypotheses of Theorem~\ref{Q:thm:main}. The following proposition shows that the threshold $1/2$ is asymptotically sharp.

\begin{proposition}\label{Q:prop:sharp}
For every finite group $G$ with $D(G)>1$, there is a triple $X,Y,Z\subseteq G$ of common size $\lfloor |G|/2\rfloor$ that satisfy the charge condition but admit no complete mapping.
\end{proposition}

\begin{proof}
Let $X,Y$ be sets of size $m=\lfloor |G|/2\rfloor$ and fix $x\in X$. Since $|G|-m\geqslant m$, we may choose an $m$-element set $Z$ disjoint from $xY$. Then $x\phi(x)\notin Z$ for every bijection $\phi:X\to Y$.
\end{proof}

Our proofs combine fractional matchings with absorption. A key ingredient in determining the sharp threshold for perfect fractional matchings is a coupling argument that exploits the coset structure of large subset trios. For absorption, we separate the algebraic construction of formal absorbers from their realisation in the prescribed dense sets.

Section~\ref{NEW:sec:notation} introduces our notation and collects some preliminary results. In Section~\ref{sec:proof-sketch}, we deduce the main theorems from two lemmas and present the cyclic construction. The section ends with an outline of the proofs of both lemmas. We obtain perfect fractional matchings in Section~\ref{MAIN:sec:almost-cover} and use them to find almost-perfect matchings in Section~\ref{RW:sec:interface}. In Section~\ref{MAIN:sec:absorbing}, we construct an absorber for a prescribed triple. Building on this construction, we obtain in Section~\ref{ST:sec:tokens} a single absorber for all sufficiently small balanced zero-charge triples disjoint from it. We conclude in Section~\ref{APP:sec:applications} with three applications and a remark.

\section{Notation and tools}\label{NEW:sec:notation}\label{PRE:sec:tools}

\subsection{Notation}

We write $[t]=\{1,\ldots,t\}$. Let $\Unif[a,b]$ denote the uniform distribution on the real interval $[a,b]$. In a hierarchy of constants, $a\ll b$ means that $a$ is sufficiently small in terms of $b$.

Throughout, $G$ is a finite group of order $n>1$ with identity $e_G$. For a subgroup $H\leqslant G$, its index in $G$ is $[G:H]=|G|/|H|$. For $h\in G$, we write $\langle h\rangle=\{h^j:j\in\mathbb Z\}$ for the cyclic subgroup generated by $h$. For $U,V\subseteq G$, write $UV=\{uv:u\in U,\ v\in V\}$ and $U^{-1}=\{u^{-1}:u\in U\}$. We write $[g,h]=ghg^{-1}h^{-1}$ for the commutator of $g,h\in G$. For any subgroup $H\leqslant G$, its commutator subgroup is $H'=[H,H]=\langle[x,y]:x,y\in H\rangle$.

For a hypergraph $H$, write $V(H)$ and $E(H)$ for its vertex and edge sets, respectively, and put $e(H)=|E(H)|$. The degree $d_H(v)$ of a vertex $v$ is the number of edges containing $v$. We denote the minimum and maximum vertex degrees by $\delta(H)$ and $\Delta(H)$, respectively. For a graph $K$, let $d_K(y,X)$ count the neighbours of $y$ in $X$ and $e_K(U,W)$ the edges between disjoint sets $U,W$.

For $U\subseteq V(H)$, let $H[U]$ denote the subhypergraph induced by $U$ and put $H-U=H[V(H)\setminus U]$. For $F\subseteq E(H)$, let $d_F(v)$ and $\Delta(F)$ denote the degree of $v$ and the maximum degree in the spanning subhypergraph $(V(H),F)$, respectively. Write $H-F$ for the hypergraph obtained from $H$ by deleting the edges in $F$.

A \emph{matching} $M$ in $H$ is a set of pairwise disjoint edges. Its size is $|M|$, and the set of vertices it covers is $V(M)=\bigcup_{e\in M}e$. We call $M$ \emph{perfect} if $V(M)=V(H)$. A \emph{fractional matching} of $H$ is a function $\psi:E(H)\to\mathbb R_{\geqslant0}$ such that $\sum_{e\ni v}\psi(e)\leqslant1$ for every $v\in V(H)$. Its weight is $\sum_{e\in E(H)}\psi(e)$, and it is perfect if equality holds at every vertex. A \emph{fractional vertex cover} of $H$ is a function $w:V(H)\to\mathbb R_{\geqslant0}$ such that $\sum_{v\in e}w(v)\geqslant1$ for every $e\in E(H)$. Its weight is $\sum_{v\in V(H)}w(v)$.

Let $G_X,G_Y,G_Z$ be disjoint copies of $G$, with $X_g,Y_g,Z_g$ denoting the respective copies of $g\in G$. Let $H_G$ be the $3$-partite $3$-uniform hypergraph on these classes with edge set $E(H_G)=\{\{X_x,Y_y,Z_z\}:x,y,z\in G,\ xyz=e_G\}$. The edge condition is invariant under cyclic permutations of the classes. The label map $\lab:V(H_G)\to G$ sends $X_g,Y_g,Z_g$ to $g$. When the class is clear, we identify a vertex with its label.

For $X,Y,Z\subseteq G$, let $H_G[X,Y,Z]$ be the subhypergraph induced by $\{X_x:x\in X\}\cup\{Y_y:y\in Y\}\cup\{Z_z:z\in Z\}$. As subscripts, $X,Y,Z$ indicate only the first, second and third positions, respectively. We write $J\in\{X,Y,Z\}$ to index these three positions even when the corresponding sets coincide. For each such $J$, let $J_g$ denote the vertex of $G_J$ labelled $g$. Complete mappings of $(X,Y,Z)$ correspond to perfect matchings in $H_G[X,Y,Z^{-1}]$.

\subsection{Tools}\label{NEW:sec:tools}

We first recall two standard concentration inequalities. The first is Chernoff's bound.

\begin{theorem}[{\cite{AlonSpencer}}]\label{TOOL:thm:concentration}
Let $T$ be a sum of independent indicator random variables and put $\mu=\mathbb{E}(T)$. Then, for every $0<\gamma<1$, $\mathbb{P}(|T-\mu|\geqslant\gamma\mu)\leqslant 2e^{-\mu\gamma^2/3}$.
\end{theorem}

The second is Hoeffding's inequality for sampling without replacement.

\begin{lemma}[{\cite[Theorems~1 and~4]{Hoeffding}}]\label{TOOL:lem:hoeffding}
Let $T$ count the marked elements in a uniformly chosen $s$-element subset of a finite set, where $s\geqslant1$. For every $t>0$, $\mathbb{P}(|T-\mathbb{E}(T)|\geqslant t)\leqslant 2e^{-2t^2/s}$.
\end{lemma}

We next collect two results on couplings of uniform distributions. A coupling of given distributions is a collection of random variables on a common probability space with those respective distributions. It is a constant-sum coupling if their sum is almost surely constant.

\begin{theorem}[{\cite[Theorem~3.1]{WangWang}}]\label{TOOL:thm:continuous-coupling}
Let $I_1,\ldots,I_d$ be real intervals of positive lengths $\ell_1,\ldots,\ell_d$, respectively. If $\ell_i\leqslant\sum_{j\neq i}\ell_j$ for every $i\in[d]$, then the uniform distributions on $I_1,\ldots,I_d$ admit a constant-sum coupling.
\end{theorem}

\begin{proposition}[{\cite[Proposition~15 of the preprint]{PRLG-discrete}}]\label{TOOL:prop:discrete-coupling}
Let $\ell_1,\ldots,\ell_d$ be positive integers. The discrete uniform distributions on $\{0,\ldots,\ell_i\}$, $i\in[d]$, admit a constant-sum coupling if and only if the continuous uniform distributions on $[0,\ell_i]$, $i\in[d]$, admit a constant-sum coupling and $\sum_{i=1}^d\ell_i$ is even.
\end{proposition}

Combining these two results gives the following lemma.

\begin{lemma}\label{TOOL:lem:uniform-coupling}
Let $I_1,I_2,I_3$ be real intervals of positive lengths $\ell_1,\ell_2,\ell_3$, respectively, satisfying $\ell_i\leqslant\sum_{j\ne i}\ell_j$ for each $i\in[3]$. Then the uniform distributions on these intervals admit a constant-sum coupling. If the endpoints are integers and the sum of the three lengths is even, the same conclusion holds for the discrete uniform distributions on $I_i\cap\mathbb Z$, with the intervals taken closed.
\end{lemma}

\begin{proof}
The continuous case follows immediately from Theorem~\ref{TOOL:thm:continuous-coupling}. For the discrete case, write $I_i=[a_i,a_i+\ell_i]$ for each $i\in[3]$. By the continuous case and Proposition~\ref{TOOL:prop:discrete-coupling}, there exist random variables $T_i$, each uniformly distributed on $\{0,\ldots,\ell_i\}$, such that $T_1+T_2+T_3$ is constant. The random variables $a_i+T_i$ give the required coupling.
\end{proof}

We next recall the duality between fractional matchings and fractional vertex covers~\cite{SchrijverLP}.

\begin{proposition}\label{TOOL:prop:duality}
For every finite hypergraph $H$, the maximum weight of a fractional matching in $H$ equals the minimum weight of a fractional vertex cover of $H$.
\end{proposition}

\begin{proof}
Let $A$ be the incidence matrix of $H$, with rows indexed by vertices and columns by edges. The maximum fractional matching and minimum fractional vertex cover problems are
$\max\{\mathbf{1}^{\mathsf T}x:Ax\leqslant\mathbf{1},\ x\geqslant0\}$
and
$\min\{\mathbf{1}^{\mathsf T}y:A^{\mathsf T}y\geqslant\mathbf{1},\ y\geqslant0\}$,
respectively. Both programs are feasible and dual to each other, so we are done.
\end{proof}

We use Kahn's theorem~\cite{Kahn} in the following form, stated by Keevash. It gives a large matching when the total weight of the edges containing any given pair of vertices is small.

\begin{theorem}[{\cite[Theorem~5.17]{KeevashRounding}}]\label{TOOL:thm:rounding}
Fix an integer $k\geqslant2$, and let $0<\delta_0\ll\eta_0\ll1$. Let $H$ be a $k$-uniform hypergraph. If a fractional matching $\psi$ satisfies $\sum_{e\supseteq\{u,v\}}\psi(e)<\delta_0$ for every pair of distinct vertices $u,v$, then $H$ has a matching of size at least $\sum_{e\in E(H)}\psi(e)-\eta_0|V(H)|$.
\end{theorem}

We now collect several results on products of subsets of finite groups. We first introduce a convolution inequality for probability distributions on finite groups. Define $(f*h)(g)=\sum_{x\in G}f(x)h(x^{-1}g)$ and $\|f\|_2=(\sum_{g\in G}|f(g)|^2)^{1/2}$ for functions $f,h:G\to\mathbb R$. Write $u_G$ for the uniform probability distribution on $G$.

\begin{theorem}[{\cite[Theorem~2.1]{BNP2008}}]\label{TOOL:thm:convolution}
Let $G$ be a nontrivial finite group of order $n$, and let $d$ be the least dimension of a nontrivial real representation of $G$. For any two probability distributions $f,h$ on $G$, we have $\|f*h-u_G\|_2\leqslant(n/d)^{1/2}\|f-u_G\|_2\|h-u_G\|_2$.
\end{theorem}

Since every nontrivial real representation of $G$ can be viewed as a nontrivial complex representation of the same dimension, we have $d\geqslant D(G)$. The following two lemmas follow from Theorem~\ref{TOOL:thm:convolution}.

\begin{lemma}\label{Q:lem:product}
Let $G$ be a nontrivial finite group of order $n$, let $X,Y,Z\subseteq G$, and let $N(X,Y,Z)$ count the pairs $(x,y)\in X\times Y$ with $xy\in Z$. Then $\bigl|N(X,Y,Z)-|X||Y||Z|/n\bigr|\leqslant\sqrt{n|X||Y||Z|/D(G)}$. In particular, $e_G\in XYZ$ whenever $|X||Y||Z|>n^3/D(G)$.
\end{lemma}

\begin{proof}
We may assume that $X,Y,Z$ are nonempty. Let $f$ and $h$ be the uniform probability distributions on $X$ and $Y$, respectively. Since $\|f-u_G\|_2\leqslant|X|^{-1/2}$ and $\|h-u_G\|_2\leqslant|Y|^{-1/2}$, Theorem~\ref{TOOL:thm:convolution} gives $\|f*h-u_G\|_2\leqslant(n/(D(G)|X||Y|))^{1/2}$. By the Cauchy--Schwarz inequality, we obtain
$$\bigl|N(X,Y,Z)-|X||Y||Z|/n\bigr|
=|X||Y|\left|\sum_{z\in Z}(f*h-u_G)(z)\right|
\leqslant\sqrt{n|X||Y||Z|/D(G)}.$$
Applying this inequality with $Z^{-1}$ in place of $Z$ gives $N(X,Y,Z^{-1})>0$ whenever $|X||Y||Z|>n^3/D(G)$, and hence $e_G\in XYZ$.
\end{proof}

The following variant of Lemma~5.1 in~\cite{Gowers} follows from Lemma~\ref{Q:lem:product}.

\begin{lemma}\label{G:lem:quasirandom-intersection}
Let $G$ be a nontrivial finite group of order $n$, let $U,V\subseteq G$, and let $0<\lambda,\eta<1$. If $|U||V|\eta D(G)\geqslant\lambda^{-2}n^2$, then there are at most $\eta n$ elements $g\in G$ such that $|U\cap gV|\leqslant(1-\lambda)|U||V|/n$.
\end{lemma}

\begin{proof}
Let $B$ be the set of elements $g\in G$ satisfying $|U\cap gV|\leqslant(1-\lambda)|U||V|/n$. Suppose that $B$ is nonempty. Since $N(B,V,U)=\sum_{g\in B}|U\cap gV|$, we have $N(B,V,U)\leqslant(1-\lambda)|B||U||V|/n$. By Lemma~\ref{Q:lem:product}, we obtain
$\lambda|B||U||V|/n\leqslant\sqrt{n|B||U||V|/D(G)}.$
Consequently, $|B|\leqslant n^3/(\lambda^2D(G)|U||V|)\leqslant\eta n$, completing the proof.
\end{proof}

The following removal lemma shows that if a product equation has few solutions, then all solutions can be eliminated by deleting a small number of elements from each set.

\begin{lemma}[{\cite[Theorem~2]{KSVGroups}}]\label{TOOL:thm:removal}
Fix an integer $k\geqslant2$, and let $0<\delta\ll\eps\ll1$. Let $G$ be a finite group of order $n$, with $U_1,\ldots,U_k\subseteq G$ and $g\in G$. If the equation $x_1\cdots x_k=g$ has fewer than $\delta n^{k-1}$ solutions with $x_i\in U_i$, then there are subsets $U_i'\subseteq U_i$ with $|U_i\setminus U_i'|\leqslant\eps n$ such that the equation has no solution with $x_i\in U_i'$.
\end{lemma}

We follow DeVos~\cite{DeVosCritical} in defining subset trios.

\begin{definition}
Let $G$ be a finite group. A triple $\Phi=(X,Y,Z)$ of subsets of $G$ is a \emph{subset trio} if $e_G\notin XYZ$. We call $X,Y,Z$ its coordinates and define containment coordinatewise. The \emph{deficiency} of $\Phi$ is $\Delta_G(\Phi)=\Delta_G(X,Y,Z)=|X|+|Y|+|Z|-|G|$. A subset trio is \emph{nontrivial} if all three coordinates are nonempty, \emph{critical} if its deficiency is positive, and \emph{maximal} if it is not properly contained in another trio.
\end{definition}

The following lemma is a consequence of DeVos's classification of maximal critical subset trios~\cite[Theorem~2.3]{DeVosCritical}. We state the form needed in our proofs and derive it in Appendix~\ref{G:app:DeVos}.

\begin{lemma}\label{G:lem:DeVos}
Let $G$ be a finite group with least prime divisor $p\geqslant5$, and let $\Phi=(U_1,U_2,U_3)$ be a nontrivial maximal critical subset trio in $G$. Then there exist a positive integer $\ell$, subgroups $G=G_1>\cdots>G_\ell$, and a sequence of subset trios $\Phi=\Phi_1,\ldots,\Phi_\ell$ such that each $\Phi_i$ is a subset trio in $G_i$ and $\Delta_{G_i}(\Phi_i)=\Delta_G(\Phi)$ for every $i\in[\ell]$. Moreover, one of the following holds.
\begin{itemize}
\item[(i)] There is a proper subgroup $H<G_\ell$ such that $\Delta_G(\Phi)=|H|$, and each coordinate of $\Phi_\ell$ is either a union of left cosets or a union of right cosets of a subgroup conjugate to $H$.
\item[(ii)] For some coordinate of $\Phi_\ell$, possibly replaced by its inverse, denoted by $U$, there are subgroups $H_1,H_2\leqslant G_\ell$ such that $H_1U=U=UH_2$, $|U|=2|H_2|$ and $\Delta_G(\Phi)=|H_1|<|H_2|$.
\end{itemize}
\end{lemma}

Recall that $G'=[G,G]$ is the commutator subgroup of $G$. Gallagher~\cite{Gallagher1962} bounded the number of commutators needed to express an element of $G'$. We use the following formulation.

\begin{lemma}[{\cite[p.~405]{Gallagher1965}}]\label{TOOL:thm:commutators}
Let $G$ be a finite group and let $r$ be a positive integer satisfying $4^r\geqslant|G'|$. Then every element $w\in G'$ can be written as $w=[x_1,y_1]\cdots[x_r,y_r]$ for some $x_i,y_i\in G$. In particular, if $G$ has order $n\geqslant2$, then every element of $G'$ is a product of at most $1+\log_4 n$ commutators.
\end{lemma}

We use the notion of bipartite robust expansion from~\cite[Section~3]{KLOSRobust}, with parameters normalised by the size of one vertex class.

\begin{definition}
Let $K$ be a balanced bipartite graph with vertex partition $(U,V)$, where $|U|=|V|=m$. For $X\subseteq U$, put $RN_{\nu,K}(X)=\{y\in V:d_K(y,X)\geqslant\nu m\}$. We say that $K$ is a bipartite robust $(\nu,\tau)$-expander with partition $(U,V)$ if $|RN_{\nu,K}(X)|\geqslant|X|+\nu m$ whenever $X\subseteq U$ and $\tau m\leqslant|X|\leqslant(1-\tau)m$.
\end{definition}

We use a robust matching template based on Montgomery's construction~\cite{Montgomery}.

\begin{lemma}[{\cite[Lemma~5.5]{GKKO-template}}]\label{TOOL:lem:template}
Let $m$ be an integer with $0<1/m\ll1$. There exists a $256$-regular bipartite graph $T$ with vertex classes $U,V$ of size $7m$ and subsets $U'\subseteq U$, $V'\subseteq V$ of size $2m$ such that $T-(X\cup Y)$ has a perfect matching whenever $X\subseteq U'$, $Y\subseteq V'$ and $|X|=|Y|\leqslant m$.
\end{lemma}

\section{Proofs of the main theorems and sharpness}
\label{sec:proof-sketch}

In this section, we derive the main theorems from the almost-perfect matching lemma and the absorption lemma. We then establish the asymptotic sharpness of the general density threshold by a construction in cyclic groups. We conclude with an outline of the proofs of the two lemmas.

\subsection{Proofs of the main theorems}

A complete mapping of $(X,Y,Z)$ corresponds to a perfect matching in $H_G[X,Y,Z^{-1}]$. The first lemma covers almost all vertices under either density hypothesis. The second supplies the absorbing set before the uncovered vertices are known. In both statements $n$ is the order of $G$, and the constants are uniform in $G$ and its least prime divisor.

\begin{lemma}[Almost-perfect matching lemma]
\label{MAIN:lem:almost-cover}
Let $0<1/n\ll\xi\ll1/C\ll\eps\ll1$. Let $G$ be a finite group of order $n$ with least prime divisor $p$, and let $X,Y,Z\subseteq G$ have common size $m$. Suppose that $m\geqslant(\rho_p+\eps)n$, or $m\geqslant(1/2+\eps)n$ and $D(G)\geqslant C$. Then $H_G[X,Y,Z]$ contains a matching covering all but at most $\xi n$ vertices in each class.
\end{lemma}

A \emph{vertex triple} of $H_G$ is a triple $\mathcal U=(U_X,U_Y,U_Z)$ of subsets of $G_X,G_Y,G_Z$, respectively. We say that $\mathcal U$ is \emph{balanced} of size $s$ if $|U_X|=|U_Y|=|U_Z|=s$. We identify every vertex triple $\mathcal U$ with the vertex set $U_X\cup U_Y\cup U_Z$, so $|\mathcal U|=3s$ when $\mathcal U$ is balanced of size $s$. The \emph{charge} of $\mathcal U$ is $\sigma(\mathcal U)=\sum_{J\in\{X,Y,Z\}}\sum_{v\in U_J}\overline{\lab(v)}$ in $G^{\ab}$. We say that $\mathcal U$ has \emph{zero charge} if $\sigma(\mathcal U)=0$. Note that for every matching $M$ in $H_G$, the vertex triple corresponding to $V(M)$ is balanced and has zero charge.

Let $H$ be a subhypergraph of $H_G$, and let $\mathcal A=(A_X,A_Y,A_Z)$ and $\mathcal S=(S_X,S_Y,S_Z)$ be two vertex triples such that $A_J,S_J\subseteq V(H)\cap G_J$ and $A_J\cap S_J=\varnothing$ for each $J\in\{X,Y,Z\}$. We say that $\mathcal A$ \emph{absorbs} $\mathcal S$ in $H$, or that $\mathcal A$ is an \emph{absorber} for $\mathcal S$ in $H$, if both $H[\mathcal A]$ and $H[\mathcal A\cup\mathcal S]$ have perfect matchings.

\begin{lemma}[Absorbing lemma]
\label{MAIN:lem:absorption}
Let $0<1/n\ll\xi\ll\alpha\ll1/C\ll\eps\ll1$. Let $G$ be a finite group of order $n$ with least prime divisor $p$, and let $X,Y,Z\subseteq G$ have common size $m$. Suppose that $m\geqslant(\rho_p+\eps)n$, or $m\geqslant(1/2+\eps)n$ and $D(G)\geqslant C$. Then there exists a balanced triple $\mathcal A$ of size at most $\alpha n$ with $\mathcal A\subseteq V(H)$ such that $\mathcal A$ is an absorber for $\mathcal S$ in $H$, where $H=H_G[X,Y,Z]$ and $\mathcal S$ is any balanced zero-charge triple of size at most $\xi n$ with $\mathcal S\subseteq V(H)\setminus\mathcal A$.
\end{lemma}

\begin{proof}[\textbf{Proof of Theorems~\ref{FM:thm:main} and~\ref{Q:thm:main}}]
Choose $0<1/n\ll\xi\ll\alpha\ll1/C\ll\eps\ll1$. Let $H=H_G[X,Y,Z^{-1}]$. In Theorem~\ref{FM:thm:main}, we have $\sigma(X)+\sigma(Y)=\sigma(Z)$ in $G^{\ab}$, while in Theorem~\ref{Q:thm:main}, this equality holds since $G^{\ab}$ is trivial. Thus, in both cases, we have that $\sigma(V(H))=\sigma(X)+\sigma(Y)-\sigma(Z)=0$.

Apply Lemma~\ref{MAIN:lem:absorption} with $\eps/2$ in place of $\eps$. We obtain a balanced triple $\mathcal A\subseteq V(H)$ of size at most $\alpha n$ that absorbs every balanced zero-charge triple $\mathcal S\subseteq V(H)\setminus\mathcal A$ of size at most $\xi n$. Since $\mathcal A$ is an absorber, $H[\mathcal A]$ has a perfect matching, and hence $\sigma(\mathcal A)=0$.

Each vertex class of $H-\mathcal A$ has size $m-|A_X|\geqslant m-\alpha n$.  Applying
Lemma~\ref{MAIN:lem:almost-cover} with $\eps/2$ in place of $\eps$, we obtain a matching $M$ in $H-\mathcal A$ such that the uncovered vertices $\mathcal S=V(H)\setminus(\mathcal A\cup V(M))$ form a balanced triple of size at most $\xi n$. Moreover, $\sigma(\mathcal S)=\sigma(V(H))-\sigma(\mathcal A)-\sigma(V(M))=0$. Since $\mathcal A$ can absorb $\mathcal S$, the hypergraph $H[\mathcal A\cup\mathcal S]$ has a perfect matching. Together with $M$, this gives a perfect matching of $H$.
\end{proof}

\subsection{Sharpness in cyclic groups}\label{RW:sec:quotient}

The density threshold in Theorem~\ref{FM:thm:main} is asymptotically sharp even for cyclic groups. We prove Proposition~\ref{APO:thm:all-orders} by constructing sets $X,Y,Z$ that satisfy the charge condition and for which $H_G[X,Y,Z^{-1}]$ has no perfect fractional matching.

\begin{proof}[\textbf{Proof of Proposition~\ref{APO:thm:all-orders}}]
Write $G=\mathbb Z_n$ additively and let $\pi:G\to\mathbb Z_p$ be reduction modulo $p$. Put $h=n/p$ and $m=\lfloor\rho_p n\rfloor-6$. By Proposition~\ref{TOOL:prop:duality}, it suffices to construct sets $X,Y,Z\subseteq G$ of common size $m$ satisfying the charge condition such that $H_G[X,Y,-Z]$ has a fractional vertex cover of weight less than $m$.

Define $w:V(H_G)\to[0,1]$ by setting $w(X_g)=w(Y_g)=w(Z_{g+1})=j/(p-1)$ for every $j\in\{0,\ldots,p-1\}$ and $g\in\pi^{-1}(j)$. For each edge $e=\{X_x,Y_y,Z_z\}\in E(H_G)$, let $a,b,c\in\{0,\ldots,p-1\}$ satisfy $\pi(x)=a$, $\pi(y)=b$ and $\pi(z-1)=c$ in $\mathbb Z_p$. Since $x+y+z=0$, we have $a+b+c\equiv-1\pmod p$, and hence $a+b+c\geqslant p-1$. Thus $\sum_{v\in e}w(v)=(a+b+c)/(p-1)\geqslant1$, so $w$ is a fractional vertex cover of $H_G$.

Recall that $\rho_p=3k(k+1)/(2p(3k-p+1))$ with $k=\lceil2(p-1)/3\rceil$. Since $2(p-1)\leqslant3k\leqslant2p+1$, we have $k\leqslant p\rho_p\leqslant k+1$, and hence $kh\leqslant\lfloor\rho_p n\rfloor\leqslant(k+1)h$. Choose a set $A$ of size $\lfloor\rho_p n\rfloor$ such that $\pi^{-1}(\{0,\ldots,k-1\})\subseteq A\subseteq\pi^{-1}(\{0,\ldots,k\})$. Let $T$ be the total weight of the vertices in $H_G[A,A,1+A]$. By the definition of $w$ and $\rho_p$, we have
$$(p-1)T=3h\sum_{j=0}^{k-1}j+3k(|A|-kh)=3k|A|-(3k-p+1)\rho_p n\leqslant(p-1)|A|.$$

Since $n\geqslant 50$ and $2/3<\rho_p\leqslant3/4$, we have $n/2<m<n$. Each weight $j/(p-1)$ occurs exactly $h$ times in each vertex class of $H_G$, so at most $n/2$ vertices in each class have weight less than $1/2$. Let $A'$ be obtained from $A$ by deleting six elements $g$ with largest $w(X_g)$. Since $|A|>n/2+6$, each deleted element $g$ satisfies $w(X_g)=w(Y_g)=w(Z_{g+1})\geqslant1/2$. Thus $|A'|=m$, and  $w$ gives  a fractional vertex cover of $H_G[A',A',1+A']$  of weight at most $T-9 \leqslant \lfloor \rho_p n\rfloor -9= m-3$.

It remains to ensure the charge condition. Set $Z=-(1+A')$ and choose an element $u\in G\setminus A'$. Since $|A'|>n/2$, we have $A'+A'=G$, so there exist $x,y\in A'$ such that $x+y=2\sigma(A')-\sigma(Z)+2u$. Set $X=(A'\setminus\{x\})\cup\{u\}$ and $Y=(A'\setminus\{y\})\cup\{u\}$. Then $|X|=|Y|=|Z|=m$ and $\sigma(X)+\sigma(Y)-\sigma(Z)=2\sigma(A')-\sigma(Z)-x-y+2u=0$. The two replacements increase the total weight by at most $2$. Thus, since $-Z=1+A'$, $w$ gives  a fractional vertex cover of  $H_G[X,Y,-Z]$  of weight at most $m-1$, completing the proof.
\end{proof}

\subsection{Outline of the proofs}

In the random setting, M\"uyesser and Pokrovskiy~\cite{MP} use randomness in both parts of the proof. It gives nearly equal vertex degrees for the R\"odl nibble to find an almost-perfect matching. It also ensures that the small constructions needed for absorption can be found in the reserved sets. For arbitrary prescribed dense sets, vertex degrees may vary widely, and the auxiliary elements needed for these constructions may be missing. We obtain an almost-perfect matching through perfect fractional matchings with small edge weights. For absorption, we first construct formal absorbers and then show how to realise them inside the prescribed sets.

\medskip
\noindent\textbf{Almost-perfect matchings.}
Without the charge condition, we determine the exact threshold for a perfect fractional matching in $H_G[X,Y,Z]$. We show that $m\geqslant\lceil\rho_p n\rceil$ suffices. This bound is best possible even for cyclic groups, since restricting the preceding cover $w$ to the $\lceil\rho_p n\rceil-1$ lightest vertices in each class gives a fractional vertex cover of weight less than $\lceil\rho_p n\rceil-1$.

For $p=2,3$, the density threshold $\rho_p=3/4$ is high enough for a direct counting argument. For $p\geqslant5$, our main idea is to use two couplings of the ranks in the same fractional vertex cover. If no perfect fractional matching exists, duality gives a cover of weight less than $m$. Order each class by nondecreasing weight and choose a uniform rank in each. Under any coupling of these ranks, the expected sum of the selected weights is less than one. Hence with positive probability the corresponding initial segments span no edge.

We choose the first coupling so that the three initial segments have total size greater than $n+n/p^2$. From DeVos's classification~\cite{DeVosCritical} we deduce that these segments can be covered by a total of $r+1$ cosets of subgroups of some prime index $r$. We then combine continuous and discrete constant-sum couplings~\cite{PRLG-discrete,WangWang} to construct a second coupling tailored to $r$. The new segments satisfy the same lower bound on their total size but require at least $r+2$ cosets of index $r$. Thus the classification must give a different prime index for the second triple.

Both couplings use the same ordering in each class, so one of the two initial segments in that class contains the other. Since the two prime indices are coprime, the intersection formula for cosets then implies that the three segments in one of the two triples have total size at most $n$, a contradiction.

In sufficiently quasirandom groups, a different coupling forces all three segments to have linear size, contradicting product mixing~\cite{BNP2008,Gowers} for $m\geqslant(1/2+\eps)n$.

We next show how to pass from perfect fractional matchings to almost-perfect matchings. Since each pair of vertices lies in at most one edge, Kahn's theorem~\cite{Kahn} reduces the problem to finding a perfect fractional matching in which every edge has weight $O(1/n)$. We use the group removal lemma~\cite{KSVGroups} to show that, with a fixed density margin, a perfect fractional matching still exists after deleting at most $\kappa n$ edges at each vertex, for some $\kappa>0$. This allows us to construct $n$ perfect fractional matchings in succession, avoiding each edge once its accumulated weight reaches a fixed constant. Averaging these matchings, as in the work on clique factors~\cite{HKP2021,Morris2025}, gives the required bound on every edge weight.

\medskip
\noindent\textbf{Absorption.}
We first construct a formal absorber for a fixed small balanced set $\mathcal S$ of zero charge. Although the individual triples in a partition of $\mathcal S$ may have nonzero charge, linking their switchers into one chain leaves a single product in $G'$ to correct. We adapt the commutator switches of M\"uyesser and Pokrovskiy~\cite{MP} to correct this product. Gallagher's bound~\cite{Gallagher1962} limits the total number of commutators to $O(\log n)$.

The formal construction allows auxiliary labels to repeat or lie outside the prescribed sets. To realise it, we use short paths in common-link graphs to replace each auxiliary vertex by a pair of available vertices that works both with and without $\mathcal S$. Our structural result on large subset trios and the group removal lemma give the required expansion. In quasirandom groups, product mixing suffices.

To choose a single absorber before $\mathcal S$ is known, we need to regroup the unused vertices into sets that can be absorbed separately. Each such set must be balanced and have zero charge, since the absorber admits a perfect matching both with and without the set. In an abelian group, three vertices with these properties already form an edge. Thus grouping the unused vertices into absorbable triples would itself require finding a perfect matching on them.

We therefore work with six vertices, two from each class. For fixed parameters $(s,t)$, we define three types of partner pairs $(v,P_{s,t}(v))$, according to whether $v$ lies in $G_X$, $G_Y$ or $G_Z$. Take any three disjoint pairs, one of each type. If the labels of their first vertices have product $g$ in class order, then those of their partners have product $g^{-1}$ in class order. Thus the two triples have zero total charge even when neither forms an edge, and the inverse products allow us to construct a constant-size absorber for the six vertices.

When the first three vertices form an edge, their partners also form an edge, which we call its partner edge. We use this property to enlarge an absorber for $\mathcal S$. For each edge of a perfect matching of the absorber, we choose parameters $(s,t)$ and add a partner edge, keeping all added edges disjoint from one another, the absorber and $\mathcal S$. The added edges extend both perfect matchings, with and without $\mathcal S$. Each matching edge and its partner contribute one pair of each type, so the enlarged absorber uses equally many pairs of all three types for each $(s,t)$.

We select disjoint partner pairs at random so that, for every admissible $\mathcal S$, we can construct such an enlarged absorber using only selected pairs. We then extend the selected families to equal sizes for each $(s,t)$, so the unused pairs of the three types also occur in equal numbers. To regroup them, we adapt distributive absorption~\cite{Montgomery,MP}. For each $(s,t)$ we use two copies of the bipartite template from~\cite{GKKO-template}. One matches the remaining $X$-type pairs to the $Y$-type pairs and the other matches the same $X$-type pairs to the $Z$-type pairs. We reserve a constant-size absorber in advance for every triple of pairs that the templates can produce.

\section{Perfect fractional matchings}\label{MAIN:sec:almost-cover}

In Sections~\ref{RW:sec:fractional} and~\ref{Q:sec:fractional}, we establish perfect fractional matchings under the general and quasirandom density hypotheses, respectively. These results are used in Section~\ref{RW:sec:interface} to prove the almost-perfect matching lemma.

We first make an observation that will be used in both cases.

\begin{observation}\label{G:obs:rank-coupling}
Let $X,Y,Z\subseteq G$ have common size $m$, and suppose that $w$ is a fractional vertex cover of $H_G[X,Y,Z]$ of weight less than $m$. Order $X=\{x_1,\ldots,x_m\}$, $Y=\{y_1,\ldots,y_m\}$ and $Z=\{z_1,\ldots,z_m\}$ so that $w(x_j),w(y_j)$ and $w(z_j)$ are nondecreasing in $j$, breaking ties arbitrarily. Fix $0<\alpha\leqslant m/n$. For $0\leqslant t<\alpha$, put $f(t)=\lfloor mt/\alpha\rfloor+1$ and let $P_1(t),P_2(t),P_3(t)$ consist of the first $f(t)$ elements of $X,Y,Z$, respectively. Then $|P_i(t)|>nt$ for every $i\in[3]$. Moreover, for any coupling of random variables $L_1,L_2,L_3$ with $L_i\sim\Unif[0,\alpha]$ for each $i\in[3]$, the triple $(P_1(L_1),P_2(L_2),P_3(L_3))$ is a nontrivial subset trio with positive probability.
\end{observation}

\begin{proof}
Since $\alpha\leqslant m/n$, we have $|P_i(t)|=\lfloor mt/\alpha\rfloor+1>nt$ for every $i\in[3]$. Moreover, each $f(L_i)$ is uniformly distributed on $[m]$, ignoring the null event $L_i=\alpha$. Since $w$ has weight less than $m$, we have $\mathbb{E}(w(x_{f(L_1)})+w(y_{f(L_2)})+w(z_{f(L_3)}))<1$. Thus the sum inside the expectation is less than one with positive probability. By the ordering of the weights, $(P_1(L_1),P_2(L_2),P_3(L_3))$ is a nontrivial subset trio whenever this occurs.
\end{proof}

\subsection{Fractional matchings in finite groups}\label{RW:sec:fractional}\label{AUD:sec:fractional-details}

\begin{lemma}\label{AS:thm:fractional}\label{G:thm:fractional-endpoint}
Let $G$ be a finite group of order $n$ with least prime divisor $p$. If $X,Y,Z\subseteq G$ have common size $m\geqslant\rho_p n$, then $H_G[X,Y,Z]$ has a perfect fractional matching.
\end{lemma}

To prove Lemma \ref{AS:thm:fractional}, we first establish a lemma that settles the case $\rho_p \geqslant 3/4$, i.e., $p=2,3$.

\begin{lemma}\label{G:lem:p=23}
Let $G$ be a group of order $n$. If $X,Y,Z\subseteq G$ have common size $m\geqslant3n/4$, then $H_G[X,Y,Z]$ has a perfect fractional matching.
\end{lemma}

\begin{proof}
By Proposition~\ref{TOOL:prop:duality}, it suffices to show that every fractional vertex cover $w$ of $H_G[X,Y,Z]$ has weight at least $m$. Let $\alpha_X,\alpha_Y,\alpha_Z$ be the minimum weights in the respective vertex classes and put $\alpha=\alpha_X+\alpha_Y+\alpha_Z$. If $\alpha\geqslant1$, then the weight of $w$ is at least $m\alpha\geqslant m$. Thus we may assume that $\alpha<1$.

To bound the total weight, fix $z\in Z$ with $w(z)=\alpha_Z$. Since $x\mapsto x^{-1}z^{-1}$ is a bijection of $G$, there are at least $2m-n$ pairwise disjoint pairs $(x,y)\in X\times Y$ with $xyz=e_G$. For each such pair, $(w(x)-\alpha_X)+(w(y)-\alpha_Y)\geqslant1-\alpha$ since $w$ is a fractional vertex cover of $H_G[X,Y,Z]$. Summing over these pairs, we obtain $\sum_{x\in X}(w(x)-\alpha_X)+\sum_{y\in Y}(w(y)-\alpha_Y)\geqslant(2m-n)(1-\alpha)$.

By cyclic symmetry, the analogous inequalities hold for the other two choices of the fixed vertex class. Adding the three inequalities and using $m\geqslant3n/4$, we obtain $2(\sum_{v\in V(H_G[X,Y,Z])}w(v)-m\alpha)\geqslant3(2m-n)(1-\alpha)\geqslant2m(1-\alpha)$. Hence the weight of $w$ is at least $m$, as required.
\end{proof}

The following structural lemma describes nontrivial critical subset trios of sufficiently large deficiency. Its proof is given later in this subsection.

\begin{lemma}\label{G:lem:large-trios}
Let $G$ be a finite group of order $n$ with least prime divisor $p\geqslant5$. Every nontrivial critical subset trio $(X,Y,Z)$ with $\Delta_G(X,Y,Z)>n/p^2$ is contained in a maximal critical subset trio $(U_1,U_2,U_3)$ such that, for some prime divisor $q$ of $n$ with $p\leqslant q<p^2$, $|U_1|+|U_2|+|U_3|=n+n/q$, and each $U_i$ is a union of left or right cosets of a subgroup of index $q$.
\end{lemma}

We use the following coupling to compare the sizes of the initial segments with the sizes of these cosets. Its proof is given later in this subsection.

\begin{lemma}\label{G:lem:adapted-coupling}
Let $p\geqslant5$ be a prime. For every prime $q\geqslant p$, there exists a coupling $(L_1,L_2,L_3)$ with $L_i\sim\Unif[0,\rho_p]$ for each $i\in[3]$ such that $L_1+L_2+L_3=3\rho_p/2$ and $\sum_{i=1}^3\lfloor qL_i\rfloor\geqslant q-1$.
\end{lemma}

We also need the following elementary fact about cosets of subgroups with coprime indices.

\begin{proposition}\label{G:prop:product}
Let $H,K$ be subgroups of a finite group $G$ of order $n$ with coprime indices $q,r$, respectively. Then any coset of $H$ intersects any coset of $K$ in exactly $n/(qr)$ elements. Consequently, if $U,V$ are unions of cosets of $H,K$, respectively, each on a fixed side, then $|U\cap V|=|U||V|/n$.
\end{proposition}

\begin{proof}
Since every right coset $Hg$ is a left coset of $g^{-1}Hg$, it suffices to consider left cosets of subgroups $H_0,K_0$ of indices $q,r$, respectively. Since $[G:H_0\cap K_0]$ is divisible by both $q$ and $r$ and is at most $qr$, we have $[G:H_0\cap K_0]=qr$. Thus $|H_0K_0|=|G|$, so any two left cosets of $H_0,K_0$ intersect, and their intersection is a left coset of $H_0\cap K_0$ of size $n/(qr)$. Summing over the cosets forming $U$ and $V$ gives the second assertion.
\end{proof}

We prove Lemma~\ref{G:thm:fractional-endpoint} first, then Lemmas~\ref{G:lem:large-trios} and~\ref{G:lem:adapted-coupling}.

\begin{proof}[\textbf{Proof of Lemma~\ref{G:thm:fractional-endpoint}}]
If $p\in\{2,3\}$, then $\rho_p=3/4$, and the result follows from Lemma~\ref{G:lem:p=23}. Thus we may assume that $p\geqslant5$.

We first record a bound on $\rho_p$. Put $k=\lceil2(p-1)/3\rceil$ and $d=3k-2(p-1)$. By the choice of $k$, the integer $d$ satisfies $0\leqslant d\leqslant2$. Moreover, $d=2$ would imply $3k=2p$, which is impossible since $p\geqslant5$ is prime. Thus $d\in\{0,1\}$. Substituting $3k=2(p-1)+d$ in the definition of $\rho_p$ and using $d^2=d$, we obtain
\begin{equation*}
1/p^2\leqslant \frac{p-1}{2p^2}\leqslant 3\rho_p/2-1=\frac{p-1}{2p(p-1+d)}\leqslant\frac1{2p}.
\end{equation*}

By Proposition~\ref{TOOL:prop:duality}, it suffices to show that every fractional vertex cover of $H_G[X,Y,Z]$ has weight at least $m$. Suppose, for a contradiction, that there is a fractional vertex cover $w$ of weight less than $m$. Let $P_i(t)$ for $i\in[3]$ be as in Observation~\ref{G:obs:rank-coupling} with $\alpha=\rho_p$.

First, applying Lemma~\ref{G:lem:adapted-coupling} with $q=p$ and Observation~\ref{G:obs:rank-coupling}, we may choose $L_1,L_2,L_3\in[0,\rho_p)$ such that $(P_1(L_1),P_2(L_2),P_3(L_3))$ is a nontrivial subset trio and $\sum_{i=1}^3L_i=3\rho_p/2$. Since $|P_i(L_i)|>nL_i$ for each $i\in[3]$, we have $\Delta_G(P_1(L_1),P_2(L_2),P_3(L_3))>(3\rho_p/2-1)n\geqslant n/p^2$. By Lemma~\ref{G:lem:large-trios}, this trio is contained in a maximal critical subset trio $(U_1,U_2,U_3)$ such that, for some prime $r$ with $p\leqslant r<p^2$, we have $\sum_{i=1}^3|U_i|=n+n/r$ and each $U_i$ is a union of cosets of a subgroup of index $r$.

We next use the index $r$ to choose a second coupling. Apply Lemma~\ref{G:lem:adapted-coupling} with $q=r$ and Observation~\ref{G:obs:rank-coupling}. We obtain $L'_1,L'_2,L'_3\in[0,\rho_p)$ such that $(P_1(L'_1),P_2(L'_2),P_3(L'_3))$ is a nontrivial subset trio, $\sum_{i=1}^3L'_i=3\rho_p/2$ and $\sum_{i=1}^3\lfloor rL'_i\rfloor\geqslant r-1$. As above, this trio has deficiency greater than $n/p^2$. By Lemma~\ref{G:lem:large-trios}, it is contained in a maximal critical subset trio $(T_1,T_2,T_3)$ such that, for some prime $s$ with $p\leqslant s<p^2$, we have $\sum_{i=1}^3|T_i|=n+n/s$ and each $T_i$ is a union of cosets of a subgroup of index $s$.

If $s=r$, then $r|T_i|/n$ is an integer for each $i\in[3]$. Since $|T_i|\geqslant|P_i(L'_i)|>nL'_i$, it follows that
$$r+1=\sum_{i=1}^3\frac{r|T_i|}{n}
\geqslant\sum_{i=1}^3\bigl(\lfloor rL'_i\rfloor+1\bigr)
\geqslant r+2,$$
a contradiction. Thus $r$ and $s$ are distinct primes.

We now compare the two triples. For each $i\in[3]$, the sets $P_i(L_i)$ and $P_i(L'_i)$ are initial segments of the same ordering, so one contains the other. Interchanging the roles of the two constructions and cyclically permuting the coordinates if necessary, we may assume that $P_i(L_i)$ is a subset of $P_i(L'_i)$ for $i=1,2$. Thus $P_i(L_i)\subseteq U_i\cap T_i$ for $i=1,2$. Since $r$ and $s$ are coprime, Proposition~\ref{G:prop:product} gives $|U_i\cap T_i|=|U_i||T_i|/n$. Using $|U_i|\geqslant n/r$, we obtain
$|U_i|-|P_i(L_i)|\geqslant |U_i|\left(1-|T_i|/n\right)
\geqslant(n-|T_i|)/r$.
Now $|T_3|\geqslant n/s$ and $\sum_{i=1}^3|T_i|=n+n/s$, so $|T_1|+|T_2|\leqslant n$. Therefore,
$\sum_{i=1}^2(|U_i|-|P_i(L_i)|)\geqslant(2n-|T_1|-|T_2|)/r\geqslant n/r$. Hence
$\sum_{i=1}^3|P_i(L_i)|\leqslant\sum_{i=1}^3|U_i|-n/r=n$,
contrary to the positive deficiency of $(P_1(L_1),P_2(L_2),P_3(L_3))$.
\end{proof}

\begin{proof}[\textbf{Proof of Lemma~\ref{G:lem:large-trios}}]
Choose a maximal subset trio $\Phi=(U_1,U_2,U_3)$ containing $(X,Y,Z)$. Enlarging the sets can only increase their deficiency, so $\Delta_G(\Phi)>n/p^2$. If $K<G$ has order $\Delta_G(\Phi)$, then $1<[G:K]=n/\Delta_G(\Phi)<p^2$. Every prime divisor of $[G:K]$ is at least $p$, so $[G:K]$ is prime. In particular, $K$ is a maximal subgroup of $G$.

Applying Lemma~\ref{G:lem:DeVos} to $\Phi$, we obtain subgroups $G=G_1>\cdots>G_\ell$ and subset trios $\Phi=\Phi_1,\ldots,\Phi_\ell$ such that $\Phi_i$ is a subset trio in $G_i$ with $\Delta_{G_i}(\Phi_i)=\Delta_G(\Phi)$ for each $i\in[\ell]$, and $\Phi_\ell$ satisfies (i) or (ii) of Lemma~\ref{G:lem:DeVos}.

We consider the two possible conclusions in turn. In (i), we have a subgroup $H<G_\ell$ of order $\Delta_G(\Phi)$ such that each coordinate of $\Phi_\ell$ is a union of left or right cosets of a conjugate of $H$. Since $H$ is a maximal subgroup of $G$ and $H<G_\ell\leqslant G$, we have $G_\ell=G$. Thus $\ell=1$ and $\Phi_\ell=\Phi$. Put $q=[G:H]$. Then $q$ is prime with $p\leqslant q<p^2$, each $U_i$ is a union of left or right cosets of a subgroup of index $q$, and $|U_1|+|U_2|+|U_3|=n+\Delta_G(\Phi)=n+n/q$, as required.

It remains to rule out (ii). In this case, we have $H_1U=U=UH_2$, $|U|=2|H_2|$ and $\Delta_G(\Phi)=|H_1|<|H_2|$. Thus $U$ is the union of two left cosets $Q_1$ and $Q_2$ of $H_2$. Fix $h\in H_1$. Since $hU=U$, for each $i\in\{1,2\}$ the left coset $hQ_i$ is contained in $U$, so $hQ_i\in\{Q_1,Q_2\}$. If $hQ_1=Q_2$, then $hQ_2=Q_1$ and $h^2Q_1=Q_1$. Since $|H_1|$ is odd, we obtain $h^{|H_1|}Q_1=hQ_1=Q_2$. Since $|\langle h\rangle|$ divides $|H_1|$, we have $h^{|H_1|}=e_G$. Therefore $hQ_1=Q_1$, and $hU=U$ then gives $hQ_2=Q_2$. Since $h$ was arbitrary, $hQ_i=Q_i$ for every $h\in H_1$ and $i\in\{1,2\}$. Fix $x\in U$. Since $xH_2$ is one of these two cosets, we have $hxH_2=xH_2$ for all $h\in H_1$, so $x^{-1}H_1x\leqslant H_2$. As $|H_1|<|H_2|$ and $2|H_2|=|U|\leqslant n$, we obtain $x^{-1}H_1x<H_2<G$. This contradicts the maximality of $x^{-1}H_1x$ in $G$, since $|x^{-1}H_1x|=\Delta_G(\Phi)$.
\end{proof}

\begin{proof}[\textbf{Proof of Lemma~\ref{G:lem:adapted-coupling}}]
We first consider $q=p$. Put $k=\lceil2(p-1)/3\rceil$ and $d=3k-2(p-1)$. Then $0\leqslant d\leqslant2$, and $d=2$ would give $3k=2p$. Since $p\geqslant5$ is prime, we have $d\in\{0,1\}$. Write $p\rho_p=k+\theta$. Substituting $2(3k-p+1)=3k+d$ in the definition of $\rho_p$ gives
$p\rho_p=3k(k+1)/(3k+d)$ and $\theta=(3-d)k/(3k+d)$.

We construct the integer and fractional parts separately. For $1\leqslant i\leqslant d$, let $I_i$ be uniform on $\{0,\ldots,k-1\}$, and for $d<i\leqslant3$, let $I_i$ be uniform on $\{0,\ldots,k\}$. All three lengths are at most $k$, and at least two equal $k$, so each length is at most the sum of the other two. The sum of their lengths is $3k-d=2(p-1)$. By Lemma~\ref{TOOL:lem:uniform-coupling}, we may choose the $I_i$ so that their sum is constant and hence equal to its expectation $p-1$.

For $1\leqslant i\leqslant d$, let $F_i\sim\Unif[\theta,1]$, and for $d<i\leqslant3$, let $F_i\sim\Unif[0,\theta]$. Since $1/2\leqslant\theta\leqslant1$ and $\theta=1$ only when $d=0$, all the intervals used have positive length. At least two have length $\theta$, and the third has length at most $\theta$. By Lemma~\ref{TOOL:lem:uniform-coupling}, we may choose the $F_i$ so that their sum is constant. Choose the triple $(F_1,F_2,F_3)$ independently of $(I_1,I_2,I_3)$.

To obtain the required marginal distributions, choose a uniform permutation $\pi$ of $[3]$ independently of both triples, and put $pL_i=I_{\pi(i)}+F_{\pi(i)}$ for $i\in[3]$. Fix $i\in[3]$. For each integer $0\leqslant j\leqslant k$, the probability that $pL_i\in[j,j+\theta)$ is $(3-d)/(3(k+1))=\theta/(k+\theta)$, since this requires $\pi(i)>d$ and $I_{\pi(i)}=j$, up to an event of probability zero. Similarly, for each integer $0\leqslant j<k$, the probability that $pL_i\in[j+\theta,j+1)$ is $d/(3k)=(1-\theta)/(k+\theta)$. These intervals partition $[0,k+\theta)$, and on each interval of positive length the conditional distribution is uniform. Thus $pL_i$ is uniform on $[0,k+\theta]$, so $L_i\sim\Unif[0,\rho_p]$. Since both $\sum_{i=1}^3I_i$ and $\sum_{i=1}^3F_i$ are constant, $\sum_{i=1}^3L_i$ equals its expectation $3\rho_p/2$. Moreover, $0\leqslant F_i<1$ almost surely, so $\sum_{i=1}^3\lfloor pL_i\rfloor=\sum_{i=1}^3 I_i=p-1$ almost surely.

Now let $q>p$ be prime. To compare $\rho_p$ and $\rho_q$, observe that
$$2p+1-3p\rho_p=3-d-3\theta=\frac{d(3-d)}{3k+d}=\frac{d}{p},$$
where the last equality follows from $d\in\{0,1\}$ and $3k=2(p-1)+d$. Thus $(p-1)/p^2\leqslant3\rho_p-2\leqslant1/p$. The same calculation with $q$ in place of $p$ gives $3\rho_q-2\leqslant1/q$. Since $q\geqslant p+2$, we have $1/q\leqslant1/(p+2)<(p-1)/p^2$, and hence $\rho_q\leqslant\rho_p$.

Applying the construction above with $q$ in place of $p$, we obtain $K_1,K_2,K_3$, each uniform on $[0,\rho_q]$, such that $\sum_{i=1}^3K_i=3\rho_q/2$ and $\sum_{i=1}^3\lfloor qK_i\rfloor=q-1$ almost surely. Put $L_i=(\rho_p/\rho_q)K_i$ for each $i\in[3]$. Then $L_i\sim\Unif[0,\rho_p]$ and $\sum_{i=1}^3L_i=3\rho_p/2$. Since $L_i\geqslant K_i$, we have $\sum_{i=1}^3\lfloor qL_i\rfloor\geqslant q-1$ almost surely, as required.
\end{proof}

\subsection{Fractional matchings in quasirandom groups}\label{Q:sec:fractional}

We next prove the corresponding result for sufficiently quasirandom groups.

\begin{lemma}\label{Q:thm:fractional}
Let $0<1/C\ll\eps\ll1$, and let $G$ be a finite group of order $n$ with $D(G)\geqslant C$. If $X,Y,Z\subseteq G$ have common size $m\geqslant(1/2+\eps)n$, then $H_G[X,Y,Z]$ has a perfect fractional matching.
\end{lemma}

\begin{proof}
By Proposition~\ref{TOOL:prop:duality}, it suffices to show that every fractional vertex cover of $H_G[X,Y,Z]$ has weight at least $m$. Suppose, for a contradiction, that there is a fractional vertex cover $w$ of weight less than $m$. Put $\alpha=1/2+\eps$ and let $P_i(t)$ for $i\in[3]$ be as in Observation~\ref{G:obs:rank-coupling}.

We choose a coupling that forces all three initial segments to have linear size. Let $T\sim\Unif[0,\alpha/3]$. As in the proof of Lemma~\ref{G:lem:adapted-coupling}, choose a uniform permutation of $[3]$ independently of $T$ and apply it to $(T,\alpha-2T,\alpha-2T)$ to obtain $(L_1,L_2,L_3)$. For each $i\in[3]$, the permutation selects $T$ with probability $1/3$ and $\alpha-2T$ with probability $2/3$. These are uniform on $[0,\alpha/3]$ and $[\alpha/3,\alpha]$, respectively, so $L_i\sim\Unif[0,\alpha]$. By Observation~\ref{G:obs:rank-coupling}, we may fix a realization for which $(P_1(L_1),P_2(L_2),P_3(L_3))$ is a nontrivial subset trio.

By cyclically permuting the three sets if necessary, we may assume that $L_1=L_2=\alpha-2T$ and $L_3=T$. Fix $z\in P_3(L_3)$. Since $e_G\notin P_1(L_1)P_2(L_2)P_3(L_3)$, the sets $P_1(L_1)$ and $z^{-1}P_2(L_2)^{-1}$ are disjoint. Thus $2n(\alpha-2T)<|P_1(L_1)|+|P_2(L_2)|\leqslant n$.

Since $\alpha=1/2+\eps$, this gives $T>\eps/2$. Moreover, $T\leqslant\alpha/3$ implies $\alpha-2T\geqslant T$. Hence $L_i>\eps/2$ for every $i\in[3]$. Since $1/C\ll\eps$ and $D(G)\geqslant C$, we obtain $\prod_{i=1}^3|P_i(L_i)|>(\eps n/2)^3>n^3/D(G)$. Lemma~\ref{Q:lem:product} now gives $e_G\in P_1(L_1)P_2(L_2)P_3(L_3)$, a contradiction.
\end{proof}

\section{From fractional to almost-perfect matchings}\label{RW:sec:interface}\label{I:sec:near-perfect}

We now use the density to obtain almost-perfect matchings from the perfect fractional matchings established in the previous section.

\begin{lemma}\label{R:prop:exterior}
Let $0<1/n\ll\xi\ll\eps\ll1$. Let $G$ be a finite group of order $n$, and let $m>n/2$ be an integer such that $H_G[U,V,W]$ has a perfect fractional matching for every choice of $m$-element subsets $U,V,W\subseteq G$. Then, for any $X,Y,Z\subseteq G$ of common size at least $m+\eps n$, $H_G[X,Y,Z]$ contains a matching leaving at most $\xi n$ vertices uncovered in each class.
\end{lemma}

\begin{proof}[\textbf{Proof of Lemma~\ref{MAIN:lem:almost-cover}}]
Put $m'=m-\eps n/2$. Then we have that $m'\geqslant(\rho_p +\eps/2)n$,  or $m'\geqslant(1/2+\eps/2)n$ and $D(G)\geqslant C$. Thus Lemma~\ref{G:thm:fractional-endpoint} and Lemma~\ref{Q:thm:fractional} with $\eps/2$ in place
of $\eps$ give a perfect fractional matching in $H_G[U,V,W]$ for every choice of $m'$-element subsets $U,V,W\subseteq G$. Since $m'>n/2$ and $m-m'\geqslant\eps n/3$, Lemma~\ref{R:prop:exterior} with $\eps/3$ in place
of $\eps$ gives a matching in $H_G[X,Y,Z]$ leaving at most $\xi n$ vertices uncovered in each class.
\end{proof}

To prove Lemma \ref{R:prop:exterior}, we first show that perfect fractional matchings survive the deletion of a small number of edges at each vertex. This allows us to construct a fractional matching with sufficiently small edge weights.

\begin{lemma}\label{G:lem:robust}
Let $0<1/n\ll\kappa\ll\eps\ll1$. Let $G$ be a finite group of order $n$, and let $m>n/2$ be an integer such that $H_G[U,V,W]$ has a perfect fractional matching for every choice of $m$-element subsets $U,V,W\subseteq G$. Then, for any $X,Y,Z\subseteq G$ of common size at least $m+\eps n$ and any $F\subseteq E(H_G[X,Y,Z])$ with $\Delta(F)\leqslant\kappa n$, $H_G[X,Y,Z]-F$ has a perfect fractional matching.
\end{lemma}

\begin{proof}
By Proposition~\ref{TOOL:prop:duality}, it suffices to show that every fractional vertex cover of $H_G[X,Y,Z]-F$ has weight at least $m_0$, where $m_0=|X|=|Y|=|Z|$. Choose $\delta$ with $\kappa\ll\delta\ll\eps$, and fix such a cover $w$. Order $X=\{x_1,\ldots,x_{m_0}\}$, $Y=\{y_1,\ldots,y_{m_0}\}$ and $Z=\{z_1,\ldots,z_{m_0}\}$ so that $w(x_i)$, $w(y_i)$ and $w(z_i)$ are nondecreasing in $i$.

Put $h=\lfloor\eps n/12\rfloor$. We greedily construct a matching $M$ of size at most $6h$ in $H_G[X,Y,Z]-F$ covering the first $2h$ vertices of each class. At each step, choose an uncovered vertex among these vertices, say $x_i$ with $i\in[2h]$ by cyclic symmetry. Each edge previously added covers at least one of these vertices, so $|M|\leqslant6h$. Since $2(m_0-6h)-n>\eps n$, there are at least $\eps n$ edges of $H_G[X,Y,Z]$ containing $x_i$ and disjoint from $M$. As $\Delta(F)\leqslant\kappa n<\eps n$, one of these edges lies outside $F$, and we add it to $M$. After at most $6h$ steps, $M$ covers the first $2h$ vertices of each class.

Let $X'=\{x'_1,\ldots,x'_{m_0-|M|}\}$, $Y'=\{y'_1,\ldots,y'_{m_0-|M|}\}$ and $Z'=\{z'_1,\ldots,z'_{m_0-|M|}\}$ consist of the elements whose corresponding vertices are not covered by $M$, in their respective original weight orders. Since $|M|\leqslant6h$, we have $m_0-|M|\geqslant m$. We next show that $\sum_{i=1}^m(w(x'_i)+w(y'_i)+w(z'_i))\geqslant m$.

In the original weight orderings, partition $X,Y,Z$ into consecutive blocks of size $h$, allowing the last block in each class to be smaller. Denote the $i$th blocks by $A_i,B_i,C_i$, respectively, where $s=\lceil m_0/h\rceil$ and $i\in[s]$. For each $i\in[s]$, let $a_i,b_i,c_i$ be the maximum weights on $A_i,B_i,C_i$, respectively. Since $m_0\leqslant n$ and $h\geqslant\eps n/24$, we have $s\leqslant24/\eps+1$.

Recall that $w$ is a fractional vertex cover of $H_G[X,Y,Z]-F$. For each $(i,j,k)\in[s]^3$ with $a_i+b_j+c_k<1$, every edge of $H_G[A_i,B_j,C_k]$ belongs to $F$, so $e(H_G[A_i,B_j,C_k])\leqslant\kappa n^2$. By Lemma~\ref{TOOL:thm:removal}, we may delete at most $\delta n$ elements from each of $A_i,B_j,C_k$ so that their remaining elements span no edge of $H_G$. Repeating this for every such triple deletes at most $s^3\delta n\leqslant h$ elements from each of $X,Y,Z$. Thus, whenever $A_i,B_j,C_k$ contain the three elements of an edge after the deletions, we have $a_i+b_j+c_k\geqslant1$.

Since $m_0\geqslant m+\eps n$, we can take $U,V,W$ to be the first $m$ elements remaining in $X,Y,Z$, respectively, in the order above. Define $w'$ on $V(H_G[U,V,W])$ by assigning $w(x'_i)$, $w(y'_i)$ and $w(z'_i)$ to the $i$th vertices of $U,V,W$, respectively, for each $i\in[m]$.

The $i$th element of $U$ belongs to some $A_j$ and has index at most $i+h$ in the ordering of $X$, since at most $h$ elements were deleted. Hence every element of $A_j$ has index at most $i+2h$. Since $M$ covers the first $2h$ elements of $X$, the index of $x'_i$ is at least $i+2h$. Therefore the weight assigned by $w'$ to the $i$th vertex of $U$ is at least $a_j$. The same holds for $V$ and $W$ with $b_j$ and $c_j$, respectively.

Every edge $e$ in $H_G[U,V,W]$ meets blocks $A_i,B_j,C_k$ with $a_i+b_j+c_k\geqslant1$, so $\sum_{v\in e}w'(v)\geqslant1$. Thus $w'$ is a fractional vertex cover of $H_G[U,V,W]$. By Proposition~\ref{TOOL:prop:duality}, since $H_G[U,V,W]$ has a perfect fractional matching, we have $ \sum_{i=1}^m(w(x'_i)+w(y'_i)+w(z'_i))\geqslant m$.

Since the sums $w(x'_i)+w(y'_i)+w(z'_i)$ are nondecreasing in $i$, each such sum with $i>m$ is at least one. Consequently, the total weight of the vertices not covered by $M$ is at least $m_0-|M|$. Moreover, every edge of $M$ has weight at least one, so the total weight of the vertices covered by $M$ is at least $|M|$. Combining the two bounds, we obtain $\sum_{v\in V(H_G[X,Y,Z])}w(v)\geqslant m_0$.
\end{proof}

\begin{proof}[\textbf{Proof of Lemma~\ref{R:prop:exterior}}]
Choose $0<1/n\ll\delta_0\ll\eta_0\ll\xi\ll\kappa\ll\eps\ll1$. Write $m_0=|X|=|Y|=|Z|$. By deleting at most two elements from each of $X,Y,Z$, obtain subsets $X',Y',Z'$ of common size $m+3s$ for some integer $s$. Since $m_0\geqslant m+\eps n$,  we have $s\geqslant\eps n/4$ and $m+3s\geqslant m+\eps n/2$.

Put $H'=H_G[X',Y',Z']$. By Lemma~\ref{G:lem:robust}, with $\eps/2$ and $\kappa$, deleting any edge set of maximum degree at most $\kappa n$ from $H'$ leaves a perfect fractional matching.

We construct perfect fractional matchings $\psi_1,\ldots,\psi_n$ of $H'$ successively. After we choose $\psi_1,\ldots,\psi_t$, let $F_t$ consist of all edges $e$ with $\sum_{j=1}^t\psi_j(e)\geqslant2/\kappa$.
Since each $\psi_j$ is perfect, for every vertex $v$ we have $(2/\kappa)d_{F_t}(v)\leqslant\sum_{e\ni v}\sum_{j=1}^t\psi_j(e)=t\leqslant n$.
Thus $\Delta(F_t)\leqslant\kappa n/2\leqslant\kappa n$. By Lemma~\ref{G:lem:robust}, we may choose $\psi_{t+1}$ as a perfect fractional matching of $H'-F_t$, starting with $F_0=\varnothing$.

Once the accumulated weight of an edge reaches $2/\kappa$, it receives no further weight in subsequent matchings. For any edge $e$,  we have $\sum_{j=1}^n\psi_j(e)\leqslant2/\kappa+1$ since $\psi_j(e)\leqslant1$. Consequently, $\psi=n^{-1}\sum_{j=1}^n\psi_j$ is a perfect fractional matching of $H'$ with $\psi(e)\leqslant(2/\kappa+1)/n$.

Since any two vertices of $H_G$ lie in at most one edge, for every pair of distinct vertices $u,v$ we have $\sum_{e\supseteq\{u,v\}}\psi(e)\leqslant(2/\kappa+1)/n<\delta_0$. The weight of $\psi$ is $m+3s$, while $|V(H')|=3(m+3s)$. By Theorem~\ref{TOOL:thm:rounding}, $H'$ contains a matching of size at least $m+3s-3\eta_0(m+3s)$. Since $m+3s\leqslant m_0\leqslant n$, this matching leaves at most $3\eta_0 n$ vertices uncovered in each class of $H'$. We now restore the at most two vertices deleted from each class at the outset and obtain a matching in $H_G[X,Y,Z]$ leaving at most $3\eta_0 n+2\leqslant\xi n$ vertices uncovered in each class, as required.
\end{proof}

\section{Absorber for any prescribed triple}\label{MAIN:sec:absorbing}
\label{Q:sec:absorption}\label{RW:sec:universal}

Throughout this section and Section~\ref{ST:sec:tokens}, let $G$ be a finite group of order $n$ with least prime divisor $p$, and let $H=H_G[X,Y,Z]$ for subsets $X,Y,Z\subseteq G$. Unless otherwise stated, assume that $|X|,|Y|,|Z|\geqslant(\rho_p+\eps)n$, or $|X|,|Y|,|Z|\geqslant(1/2+\eps)n$ and $D(G)\geqslant C$, where $1/C\ll\eps$.

In this section, we construct an absorber in $H$ for a prescribed small balanced zero-charge triple $\mathcal S\subseteq V(H)$. In Section~\ref{SIM:sec:assembly}, we first construct a formal absorber for $\mathcal S$. In Section~\ref{ABS:sec:local}, we use this formal absorber to obtain an absorber for $\mathcal S$ in $H$, with many pairwise disjoint choices at each step. We use this flexibility in Section~\ref{ST:sec:tokens} to prove Lemma~\ref{MAIN:lem:absorption}.

\subsection{Formal absorbers}
\label{SIM:sec:assembly}

We first construct a formal absorber for a balanced zero-charge triple $\mathcal S$. M\"uyesser and Pokrovskiy~\cite[Lemmas~5.7 and~5.12]{MP} use commutator switches to connect vertices in the same part whose labels have the same image in $G^{\ab}$. Inspired by their approach, we use commutators to close a chain of switchers associated with the vertices of $\mathcal S$.

For each $J\in\{X,Y,Z\}$, form $\Gamma_J$ from $G_J$ by adjoining \emph{auxiliary vertices}. We extend the label map to these vertices, allowing each $g\in G$ to label as many auxiliary vertices in each class as needed. Let $\Gamma$ be the $3$-partite $3$-uniform hypergraph with vertex classes $\Gamma_X,\Gamma_Y,\Gamma_Z$ in which $x\in\Gamma_X$, $y\in\Gamma_Y$ and $z\in\Gamma_Z$ form an edge if and only if $\lab(x)\lab(y)\lab(z)=e_G$.
We call the edges of $\Gamma$ \emph{formal edges}. Note that $\Gamma[V(H_G)]=H_G$.

The definitions of vertex triples, balance, charge and absorption extend naturally to $\Gamma$, with $\Gamma_J$ in place of $G_J$ for each $J\in\{X,Y,Z\}$.

For a balanced zero-charge triple $\mathcal S$ of $\Gamma$, a vertex triple $\mathcal R$ consisting of auxiliary vertices is a \emph{formal absorber} for $\mathcal S$ if $\mathcal R$ absorbs $\mathcal S$ in $\Gamma$.

In the following two constructions, the vertices $x_i$, $y_i$ and $z_i$ lie in $\Gamma_X$, $\Gamma_Y$ and $\Gamma_Z$, respectively. All vertices are distinct, but their group labels need not be distinct.

\begin{definition}[$(T,t)$-switcher]
Let $T=\{x_0,y_0,z_0\}$ consist of one vertex from each part of $\Gamma$, with respective group labels $a,b,c$, and let $t\in G$. A set $R\subseteq V(\Gamma)\setminus T$ is a $(T,t)$-switcher if it contains distinct vertices $y,y'\in\Gamma_Y$ with $\lab(y)=t$ and $\lab(y')=t(cab)^{-1}$, and both $\Gamma[R\setminus\{y'\}]$ and $\Gamma[(R\cup T)\setminus\{y\}]$ have perfect matchings.
\end{definition}

\begin{figure}[htbp]
\centering
\begin{tikzpicture}[x=3.2cm,y=1.25cm]
  \coordinate (aX) at (0,2);
  \coordinate (bX) at (3,2);
  \coordinate (rX) at (1,2);
  \coordinate (aY) at (0,1);
  \coordinate (bY) at (3,1);
  \coordinate (aYp) at (2,1);
  \coordinate (rY) at (1,1);
  \coordinate (aZ) at (0,0);
  \coordinate (bZ) at (3,0);
  \coordinate (rZ) at (1,0);

  \draw[matchred,draw=black] (aX) -- (aY) -- (aZ);
  \draw[matchred,draw=black] (bX) -- (bY) -- (bZ);
  \draw[matchblue] (aX) -- (aYp) -- (rZ);
  \draw[matchblue] (rX) -- (bY);
  \draw[matchblue] (bY) .. controls +(0.85cm,-0.35cm)
    and +(0.85cm,0.35cm) .. (bZ);
  \draw[matchblue] (bX) -- (rY) -- (aZ);

  \node[aux] at (aX) {$abt^{-1}$};
  \node[aux] at (bX) {$a$};
  \node[aux,fill=white,dashed] at (rX) {$a$};
  \node[aux] at (aY) {$t$};
  \node[aux] at (bY) {$a^{-1}$};
  \node[aux] at (aYp) {$t(cab)^{-1}$};
  \node[aux,fill=white,dashed] at (rY) {$b$};
  \node[aux] at (aZ) {$(ab)^{-1}$};
  \node[aux] at (bZ) {$e_G$};
  \node[aux,fill=white,dashed] at (rZ) {$c$};
\end{tikzpicture}
\caption[{The $(T,t)$-switcher}]{The $(T,t)$-switcher. Distinct vertices may share a label.\newline Solid black and dashed blue edges show the two matchings.}
\label{fig:Tt-switcher-rhp}
\end{figure}
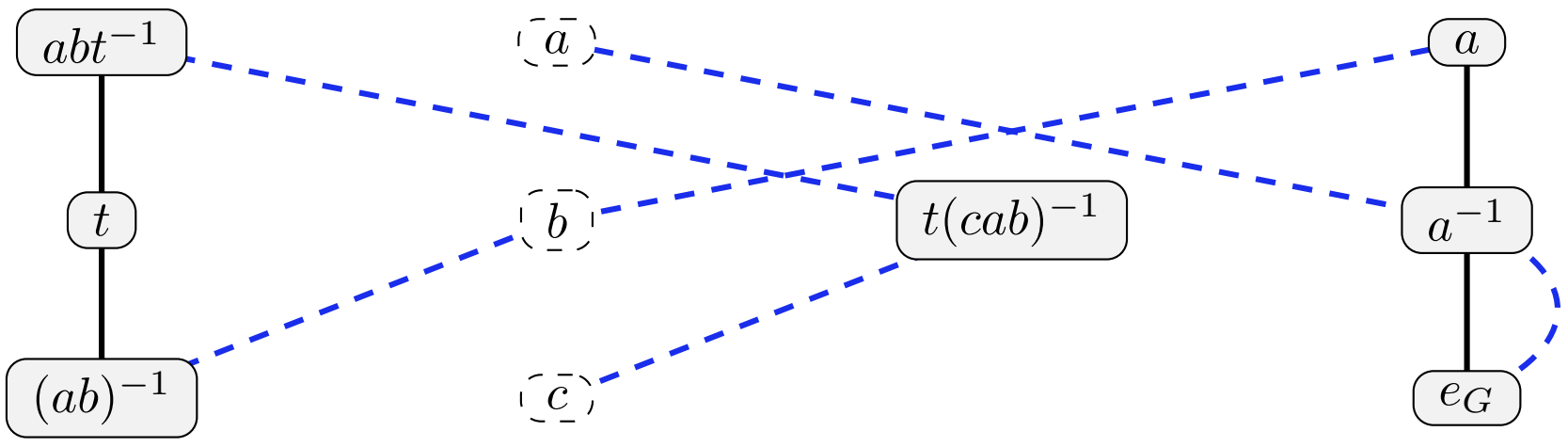

Take two pairwise disjoint formal edges $\{x_1,y_1,z_1\}$ and $\{x_2,y_2,z_2\}$ disjoint from $T$, with respective label triples $(abt^{-1},t,(ab)^{-1})$ and $(a,a^{-1},e_G)$. Choose a further vertex $y_3\in\Gamma_Y$ with label $t(cab)^{-1}$, distinct from the vertices already chosen and those of $T$, and let $R$ consist of these seven vertices. The two edges form a perfect matching of $\Gamma[R\setminus\{y_3\}]$. The triples $\{x_1,y_3,z_0\}$, $\{x_0,y_2,z_2\}$ and $\{x_2,y_0,z_1\}$ have label products $(abt^{-1})t(cab)^{-1}c$, $aa^{-1}e_G$ and $ab(ab)^{-1}$, all equal to $e_G$, and form a perfect matching of $\Gamma[(R\cup T)\setminus\{y_1\}]$. Thus $R$ is a $(T,t)$-switcher with $y=y_1$ and $y'=y_3$, as shown in Figure~\ref{fig:Tt-switcher-rhp}.

The second switcher changes the label of the connecting vertex from $t$ to $t[g,h]$.

\begin{definition}[{$([g,h],t)$-switcher}]
Let $g,h,t\in G$. A set $R\subseteq V(\Gamma)$ is a $([g,h],t)$-switcher if it contains distinct vertices $y,y'\in\Gamma_Y$ with $\lab(y)=t$ and $\lab(y')=t[g,h]$, and both $\Gamma[R\setminus\{y'\}]$ and $\Gamma[R\setminus\{y\}]$ have perfect matchings.
\end{definition}

Take three pairwise disjoint formal edges $\{x_1,y_1,z_1\}$, $\{x_2,y_2,z_2\}$ and $\{x_3,y_3,z_3\}$, with respective label triples $(g^{-1}t^{-1},t,g)$, $(h^{-1}g^{-1}t^{-1},tg,h)$ and $(gh^{-1}g^{-1}t^{-1},tghg^{-1},e_G)$. Choose a further vertex $y_4\in\Gamma_Y$ with label $t[g,h]$, distinct from the vertices already chosen, and let $R$ consist of these ten vertices. The three edges form a perfect matching of $\Gamma[R\setminus\{y_4\}]$. The triples $\{x_1,y_2,z_3\}$, $\{x_2,y_3,z_1\}$ and $\{x_3,y_4,z_2\}$ have label products $g^{-1}t^{-1}(tg)e_G$, $h^{-1}g^{-1}t^{-1}(tghg^{-1})g$ and $gh^{-1}g^{-1}t^{-1}(t[g,h])h$, all equal to $e_G$, and form a perfect matching of $\Gamma[R\setminus\{y_1\}]$. Thus $R$ is a $([g,h],t)$-switcher with $y=y_1$ and $y'=y_4$, as shown in Figure~\ref{fig:comm-switcher-rhp}.

\begin{figure}[htbp]
\centering
\begin{tikzpicture}[x=3.2cm,y=1.25cm]
  \coordinate (uX)  at (0,2);
  \coordinate (vX)  at (1,2);
  \coordinate (wX)  at (2,2);
  \coordinate (uY)  at (0,1);
  \coordinate (vY)  at (1,1);
  \coordinate (wY)  at (2,1);
  \coordinate (upY) at (3,1);

  \coordinate (uZ)  at (0,0);
  \coordinate (vZ)  at (1,0);
  \coordinate (wZ)  at (2,0);

  \draw[matchred,draw=black] (uX) -- (uY) -- (uZ);
  \draw[matchred,draw=black] (vX) -- (vY) -- (vZ);
  \draw[matchred,draw=black] (wX) -- (wY) -- (wZ);

  \draw[matchblue] (uX) -- (vY) -- (wZ);
  \draw[matchblue] (vX) -- (wY) -- (uZ);
  \draw[matchblue] (wX) -- (upY) -- (vZ);

  \node[aux] at (uX) {$g^{-1}t^{-1}$};
  \node[aux] at (vX) {$h^{-1}g^{-1}t^{-1}$};
  \node[aux] at (wX) {$gh^{-1}g^{-1}t^{-1}$};

  \node[aux] at (uY)  {$t$};
  \node[aux] at (vY)  {$tg$};
  \node[aux] at (wY)  {$tghg^{-1}$};
  \node[aux] at (upY) {$t[g,h]$};

  \node[aux] at (uZ) {$g$};
  \node[aux] at (vZ) {$h$};
  \node[aux] at (wZ) {$e_G$};

\end{tikzpicture}
\caption[{The $([g,h],t)$-switcher}]{The $([g,h],t)$-switcher. Distinct vertices may share a label.\newline Solid black and dashed blue edges show the two matchings.}
\label{fig:comm-switcher-rhp}
\end{figure}

\begin{lemma}
\label{SIM:lem:equations}
Let $\mathcal S=(S_X,S_Y,S_Z)$ be a balanced zero-charge triple of $\Gamma$ of size $k\geqslant1$. Then there exists a formal absorber $\mathcal R$ for $\mathcal S$ of size at most $2k+O(\log n)$ with perfect matchings $M$ in $\Gamma[\mathcal R]$ and $M'$ in $\Gamma[\mathcal R\cup\mathcal S]$ such that every edge of $M'$ contains at most one vertex of $\mathcal S$.

Moreover, if there are orderings $S_X=\{x_1,\ldots,x_k\}$, $S_Y=\{y_1,\ldots,y_k\}$ and $S_Z=\{z_1,\ldots,z_k\}$ such that $
 \bigl(\lab(x_k)\lab(y_k)\lab(z_k)\bigr)\cdots
 \bigl(\lab(x_1)\lab(y_1)\lab(z_1)\bigr)=e_G,$
then $\mathcal R$ can be chosen to have size $2k$.
\end{lemma}

\begin{proof}
Choose orderings $S_X=\{x_1,\ldots,x_k\}$, $S_Y=\{y_1,\ldots,y_k\}$ and $S_Z=\{z_1,\ldots,z_k\}$. For each $i\in[k]$, put $T_i=\{x_i,y_i,z_i\}$ and $d_i=\lab(z_i)\lab(x_i)\lab(y_i)$. Put $W=d_k\cdots d_1$. Since $\bar W=\sigma(\mathcal S)=0$, we have $W\in G'$. By Lemma~\ref{TOOL:thm:commutators}, we may write $W=[g_1,h_1]\cdots[g_r,h_r]$ with $r=O(\log n)$, taking $r=0$ if $W=e_G$.

Put $t_0=e_G$ and $t_i=t_{i-1}d_i^{-1}$ for each $i\in[k]$. Since $t_k=W^{-1}$, setting $t_{k+j}=t_{k+j-1}[g_j,h_j]$ for each $j\in[r]$ gives $t_{k+r}=W^{-1}W=t_0$.

We use the construction of a $(T_i,t_{i-1})$-switcher for each $i\in[k]$ and that of a $([g_j,h_j],t_{k+j-1})$-switcher for each $j\in[r]$. For each $i\in[k+r]$, let $y_i^-$ and $y_i^+$ denote the two specified vertices in $\Gamma_Y$ with labels $t_{i-1}$ and $t_i$, respectively. Since $t_{k+r}=t_0$, we have $\lab(y_i^+)=\lab(y_{i+1}^-)$ for each $i\in[k+r]$, taking the indices cyclically. Since these vertices are newly adjoined auxiliary vertices and the constructions depend only on their parts and labels, we may choose them so that $y_i^+=y_{i+1}^-$ for each $i\in[k+r]$. We choose all other vertices of the switcher sets to be distinct auxiliary vertices outside $\mathcal S$ and distinct from these common vertices, and choose the vertices $y_i^+$ for $i\in[k+r]$ to be pairwise distinct and outside $\mathcal S$.

For each $i\in[k+r]$, let $R_i$ consist of the vertices of the $i$th switcher set other than $y_i^-$ and $y_i^+$, and put $T_i=\varnothing$ for $k<i\leqslant k+r$. By the constructions of the two switchers, there are perfect matchings $M_i$ in $\Gamma[R_i\cup\{y_i^-\}]$ and $M_i'$ in $\Gamma[R_i\cup T_i\cup\{y_i^+\}]$ such that every edge of $M_i'$ contains at most one vertex of $T_i$. When $k+r=1$, we first construct the switcher with distinct vertices $y_1^-$ and $y_1^+$ and then identify them. This identification preserves both matchings, since the two vertices have the same label and each matching covers exactly one of them.

Let $\mathcal R$ be the vertex triple formed by the union of the switcher sets. Since $y_i^+=y_{i+1}^-$ for each $i\in[k+r]$, the sets $R_i\cup\{y_i^-\}$ partition $\mathcal R$, and the sets $R_i\cup T_i\cup\{y_i^+\}$ partition $\mathcal R\cup\mathcal S$. Thus $M=\bigcup_{i\in[k+r]}M_i$ and $M'=\bigcup_{i\in[k+r]}M_i'$ are perfect matchings of $\Gamma[\mathcal R]$ and $\Gamma[\mathcal R\cup\mathcal S]$, respectively. Moreover, every edge of $M'$ contains at most one vertex of $\mathcal S$.

Therefore, $\mathcal R$ is a formal absorber for $\mathcal S$. Since $|R_i|=5$ for $i\in[k]$ and $|R_i|=8$ for $k<i\leqslant k+r$, we have $|\mathcal R|=5k+8r+k+r=6k+9r$. Hence $\mathcal R$ is balanced of size $2k+3r=2k+O(\log n)$.

For the moreover part, use the orderings in the hypothesis and take $T_i=\{x_i,y_i,z_{i+1}\}$ at the beginning of the proof, where $z_{k+1}=z_1$. The resulting product $W$ is obtained from the product in the hypothesis by moving its final factor $\lab(z_1)$ to the front. Thus $W=e_G$, and we may take $r=0$, giving a formal absorber of size $2k$.
\end{proof}

\subsection{Absorbers in \texorpdfstring{$H$}{H}}
\label{ABS:sec:local}

Let $\mathcal S\subseteq V(H)$ be a small balanced zero-charge triple. We now use a formal absorber for $\mathcal S$ given by Lemma~\ref{SIM:lem:equations} to construct an absorber for $\mathcal S$ in $H$. The construction replaces each auxiliary vertex of the formal absorber by a pair of vertices of $H$ and provides many pairwise disjoint choices at each step.

\begin{definition}[Feasible replacement]
For an auxiliary vertex $h\in\Gamma_J$, a \emph{feasible replacement} of $h$ is a pair $P\subseteq V(H)$ such that $P\cup\{J_{\lab(h)}\}\in E(H_G)$.

For a formal edge $e$ containing at least two auxiliary vertices and satisfying $e\cap V(H_G)\subseteq V(H)$, a \emph{feasible replacement set} $W_e$ for $e$ is the union of pairwise disjoint feasible replacements, one for each auxiliary vertex of $e$, all disjoint from $e\cap V(H)$.
\end{definition}

\begin{lemma}
\label{SIM:thm:private}
Let $0<1/n\ll\xi\ll\kappa\ll\eps''\ll\eps'\ll1/N\ll1/C\ll\eps\ll1$. Let $\mathcal B\subseteq V(H)$ and $F\subseteq E(H)$ with $|\mathcal B|,\Delta(F)\leqslant\kappa n$. Let $\mathcal S\subseteq V(H)$ be a balanced zero-charge triple of size $t\leqslant\xi n$. Suppose that $\mathcal R_0$ is a formal absorber for $\mathcal S$ of size $r\leqslant3\xi n$, with perfect matchings $M$ and $M'$ in $\Gamma[\mathcal R_0]$ and $\Gamma[\mathcal R_0\cup\mathcal S]$, respectively, such that every edge of $M'$ meets $\mathcal S$ in at most one vertex.

Then there exists an absorber $\mathcal R=\bigcup_{k\in[2r+t]}R_k$ for $\mathcal S$ in $H-F$, where the sets $R_k\subseteq V(H)\setminus(\mathcal B\cup\mathcal S)$ are pairwise disjoint. For each $k\in[2r+t]$, we have $|R_k|\leqslant N$, and $(H-F)[R_k]$ has a perfect matching $M_k$.

Moreover, the sets $R_k$ can be chosen successively, with at least $\eps''n$ pairwise disjoint choices at each step, any of which, together with its corresponding replacement pairs, allows the construction to be completed.
\end{lemma}

Each vertex of $\mathcal R_0$ occurs once in each of the two formal matchings $M$ and $M'$. Its replacement is chosen at its first occurrence and used unchanged at its second occurrence. To prove Lemma \ref{SIM:thm:private}, we use the following local lemma.

\begin{lemma}
\label{ABS:lem:local-realization}
Let $0<1/n\ll\kappa\ll\eps'\ll1/N\ll1/C\ll\eps\ll1$. Let $\mathcal B\subseteq V(H)$ and $F\subseteq E(H)$ with $|\mathcal B|,\Delta(F)\leqslant\kappa n$. Let $e$ be a formal edge containing at least two auxiliary vertices and satisfying $e\cap V(H_G)\subseteq V(H)$, and put $V_e=e\cap V(H)$. Then $e$ has at least $\eps' n$ pairwise disjoint feasible replacement sets avoiding $\mathcal B$.

Moreover, for every feasible replacement set $W_e$ for $e$, there are at least $\eps' n$ pairwise disjoint sets $R_e\subseteq V(H)\setminus(\mathcal B\cup V_e\cup W_e)$ such that $|R_e\cup W_e|\leqslant N$ and both $(H-F)[R_e\cup V_e]$ and $(H-F)[R_e\cup W_e]$ have perfect matchings.
\end{lemma}

\begin{proof}[\textbf{Proof of Lemma~\ref{SIM:thm:private}}]
List the edges of $M'$ followed by those of $M$ as $e_1,\ldots,e_{2r+t}$, counting any common edge twice. We choose the sets $R_k$ successively.

For each $k\in[r+t]$, by Lemma~\ref{ABS:lem:local-realization}, we can choose a feasible replacement set $W_{e_k}$ and a set $R_k\subseteq V(H)\setminus(\mathcal B\cup V_{e_k})$ with $W_{e_k}\subseteq R_k$ and $|R_k|\leqslant N$, such that both $(H-F)[R_k]$ and $(H-F)[(R_k\setminus W_{e_k})\cup V_{e_k}]$ have perfect matchings. Moreover, we can greedily obtain at least $2\eps''n$ pairwise disjoint choices for $R_k$, since the previously chosen sets in this family contain at most $2\eps''Nn\ll\eps' n$ vertices.

For each $r+t<k\leqslant2r+t$, the replacement pairs forming $W_{e_k}$ have already been chosen, since each auxiliary vertex of $\mathcal R_0$ lies in exactly one edge of each of $M$ and $M'$. By Lemma~\ref{ABS:lem:local-realization}, there are at least $\eps' n$ pairwise disjoint choices for $R_k\subseteq V(H)\setminus(\mathcal B\cup W_{e_k})$ with $|R_k|\leqslant N$, such that both $(H-F)[R_k]$ and $(H-F)[R_k\cup W_{e_k}]$ have perfect matchings.

At each step, we choose $R_k$ to be disjoint from $\mathcal S$ and all previously chosen sets. Since $3t+(2r+t)N\ll\eps''n$, there are at least $\eps''n$ choices for $R_k$, any of which, together with its corresponding replacement pairs, allows the construction to be completed. In particular, the replacement pairs of distinct auxiliary vertices of $\mathcal R_0$ are pairwise disjoint.

Put $\mathcal R=\bigcup_{k\in[2r+t]}R_k$. For each $k\in[2r+t]$, let $M_k$ be a perfect matching of $(H-F)[R_k]$. Thus $\bigcup_{k\in[2r+t]}M_k$ is a perfect matching of $(H-F)[\mathcal R]$.

For each $k\in[r+t]$, take a perfect matching of $(H-F)[(R_k\setminus W_{e_k})\cup V_{e_k}]$, and for each $r+t<k\leqslant2r+t$, take a perfect matching of $(H-F)[R_k\cup W_{e_k}]$. Since each auxiliary vertex of $\mathcal R_0$ lies in exactly one edge of each of $M$ and $M'$, the replacement sets corresponding to $M$ and those corresponding to $M'$ partition the same vertex set. Moreover, the nonempty sets $V_{e_k}$ for $k\in[r+t]$ partition $\mathcal S$. Thus the above matchings together form a perfect matching of $(H-F)[\mathcal R\cup\mathcal S]$. Therefore, $\mathcal R$ absorbs $\mathcal S$ in $H-F$, as required.
\end{proof}

\begin{remark}
\label{SIM:rem:polynomial-families}
For fixed $\mathcal B$ and $F$, the families in the above proof depend only on the \emph{form} of each edge: its three labels and, for edges of $M'$, which vertex (if any) belongs to $V(H)$, or, for edges of $M$, its prescribed replacement pairs. Since each auxiliary vertex has at most $n$ feasible replacements, there are $O(n^6)$ forms in total.

Thus, independently of $\mathcal S$, $\mathcal R_0$, $M$ and $M'$, we may fix a family of at least $2\eps''n$ pairwise disjoint choices for each form, together with their corresponding replacement pairs and perfect matchings, and make all successive choices from these families.
\end{remark}

To prove Lemma~\ref{ABS:lem:local-realization}, we use the following lemma. For $r\in X$ and $s\in Z^{-1}$, we say that $g\in G\setminus\{e_G\}$ is \emph{compatible} with $(r,s)$ if $r\in X\cap gX$ and $s\in Z^{-1}\cap gZ^{-1}$. The set of compatible elements is $(rX^{-1}\cap sZ)\setminus\{e_G\}$ and has size at least $\eps n$ under either density hypothesis.

\begin{lemma}
\label{ABS:lem:short-switch}
Let $0<1/n\ll\kappa\ll\zeta\ll1/N'\ll1/C\ll\eta\ll\eps\ll1$, and let $F\subseteq E(H)$ with $\Delta(F)\leqslant\kappa n$. For any $r\in X$ and $s\in Z^{-1}$, all but at most $\eta n$ elements $g$ compatible with $(r,s)$ satisfy the following property. Let $U_g=\{X_r,Z_{s^{-1}}\}$ and $W_g=\{X_{g^{-1}r},Z_{s^{-1}g}\}$. For every $\mathcal B\subseteq V(H)$ with $|\mathcal B|\leqslant\kappa n$, there are at least $\zeta n$ pairwise disjoint sets $R\subseteq V(H)\setminus(\mathcal B\cup U_g\cup W_g)$ with $|R|\leqslant N'$ such that both $(H-F)[R\cup U_g]$ and $(H-F)[R\cup W_g]$ have perfect matchings.
\end{lemma}

\begin{proof}[\textbf{Proof of Lemma~\ref{ABS:lem:local-realization}}]
Let $e=\{v_X,v_Y,v_Z\}$ be a formal edge with $v_J\in\Gamma_J$ for each $J\in\{X,Y,Z\}$. Suppose that $e$ contains at least two auxiliary vertices and that $e\cap V(H_G)\subseteq V(H)$. Put $a=\lab(v_X)$, $b=\lab(v_Y)$ and $c=\lab(v_Z)$, so $abc=e_G$. By cyclic symmetry, we may assume that $V_e\subseteq\{X_a\}$.

Choose $\kappa\ll\eps'\ll1/N\ll\delta\ll\zeta\ll1/N'\ll1/C\ll\eta\ll\eps$. Put $U=Y\cap a^{-1}Z^{-1}$, $V=Z\cap b^{-1}X^{-1}$ and $W=X\cap c^{-1}Y^{-1}$. Under either density hypothesis, we have $|U|,|V|,|W|\geqslant2\eps n$.

We first find many feasible replacement sets for $e$. Suppose that fewer than $\eps' n$ such sets have been chosen. For each auxiliary vertex of $e$, choose a feasible replacement pair avoiding $\mathcal B\cup V_e$, all previously chosen replacement sets and the pairs already chosen for the current replacement set. Since the feasible replacement pairs of each auxiliary vertex are pairwise disjoint and there are at least $2\eps n$ such pairs by the bounds on $|U|,|V|,|W|$, these choices are possible as at most $\kappa n+6\eps' n+O(1)\ll\eps n$ vertices are forbidden at each step. Their union is a feasible replacement set for $e$. Repeating the construction gives at least $\eps' n$ pairwise disjoint feasible replacement sets avoiding $\mathcal B$.

Now fix a feasible replacement set $W_e$ for $e$. Suppose that fewer than $\eps' n$ sets $R_e$ satisfying the conclusion have been chosen. Let $\mathcal B'$ be the union of $\mathcal B$, $V_e$, $W_e$ and all previously chosen sets $R_e$. Since every such set has size at most $N$, we have $|\mathcal B'|\leqslant\kappa n+\eps' Nn+O(1)\leqslant\delta n$.

Put $H'=H-F$. Throughout the remainder of the proof, we apply Lemma~\ref{ABS:lem:short-switch} with $2\delta$ in place of $\kappa$. We say that a compatible element $g$ is good for $(r,s)$ if it satisfies the conclusion of Lemma~\ref{ABS:lem:short-switch}.

If $|X|,|Y|,|Z|\geqslant(\rho_p+\eps)n$, then the pigeonhole principle gives $|W\cap c^{-1}vX|,|U\cap bvZ^{-1}|\geqslant3\eps n$ for every $v\in V$, since $\rho_p\geqslant2/3$. If $|X|,|Y|,|Z|\geqslant(1/2+\eps)n$ and $D(G)\geqslant C$, then Lemma~\ref{G:lem:quasirandom-intersection}, applied to each intersection with at most $\eps n/2$ exceptional elements, shows that at least $\eps n$ elements $v\in V$ satisfy $|W\cap c^{-1}vX|,|U\cap bvZ^{-1}|\geqslant\eps n/2$. Hence there are at least $\eps^3n^3/4$ triples $(u,v,w)$ such that $v\in V$, $w\in W\cap c^{-1}vX$ and $u\in U\cap bvZ^{-1}$.

For each such triple, put $g=v^{-1}c$, $r=v^{-1}cw$ and $s=v^{-1}b^{-1}u$. Then $r\in X$ and $s\in Z^{-1}$. Moreover, $g^{-1}r=w\in X$ and $g^{-1}s=au\in Z^{-1}$, so $r\in X\cap gX$ and $s\in Z^{-1}\cap gZ^{-1}$. Thus $g$ is compatible with $(r,s)$ whenever $g\neq e_G$. We also have $s^{-1}g=u^{-1}a^{-1}$, so the corresponding pairs in Lemma~\ref{ABS:lem:short-switch} are $U_g=\{X_r,Z_{s^{-1}}\}$ and $W_g=\{X_w,Z_{u^{-1}a^{-1}}\}$. For every fixed pair $(r,s)$, Lemma~\ref{ABS:lem:short-switch} shows that all but at most $\eta n$ compatible elements $g$ are good for $(r,s)$. Since $(r,s,g)$ determines $(u,v,w)$, at most $\eta n^3+n^2$ triples give $g=e_G$ or an element $g$ that is not good for $(r,s)$.

For each $J$ with $v_J\notin V_e$, let $P_J^*$ be the replacement pair of $v_J$ in $W_e$. Put $\Pi_X(u)=\{Y_u,Z_{u^{-1}a^{-1}}\}$, $\Pi_Y(v)=\{Z_v,X_{v^{-1}b^{-1}}\}$ and $\Pi_Z(w)=\{X_w,Y_{w^{-1}c^{-1}}\}$. These are feasible replacements of $v_X,v_Y,v_Z$, respectively, whenever the corresponding vertex is auxiliary. For the auxiliary vertices among $v_X,v_Y,v_Z$, write the corresponding replacement pairs as $P_X^*=\Pi_X(u_*)$, $P_Y^*=\Pi_Y(v_*)$ and $P_Z^*=\Pi_Z(w_*)$, with fixed parameters $u_*\in U$, $v_*\in V$ and $w_*\in W$, respectively. Write $P_X=\Pi_X(u)$, $P_Y=\Pi_Y(v)$ and $P_Z=\Pi_Z(w)$.

For example, if $v_Y\notin V_e$ and $P_Y^*=\Pi_Y(v_*)$, then for every $v\in V\setminus\{v_*\}$, the element $v_*^{-1}v$ is compatible with $(v_*^{-1}b^{-1},v_*^{-1})$, and the two corresponding pairs in Lemma~\ref{ABS:lem:short-switch} are precisely $P_Y^*$ and $\Pi_Y(v)$. Hence all but at most $\eta n$ such elements are good, and only $v=v_*$ gives the identity. The cases $J=X$ and $J=Z$ follow by cyclic symmetry. Therefore, for each $J$ with $v_J\notin V_e$, all but at most $\eta n+1$ choices of the parameter defining $P_J$ give a good nonidentity switch between $P_J^*$ and $P_J$.

Recall that there are at least $\eps^3n^3/4$ candidate triples $(u,v,w)$. We may therefore choose $(u,v,w)$ so that $g\neq e_G$ is good for $(r,s)$ and the switching element between $P_J^*$ and $P_J$ is good and distinct from $e_G$ whenever $v_J\notin V_e$. We also require the eight vertices $Y_u,\allowbreak Z_{u^{-1}a^{-1}},\allowbreak Z_v,\allowbreak X_{v^{-1}b^{-1}},\allowbreak X_w,\allowbreak Y_{w^{-1}c^{-1}},\allowbreak X_r,\allowbreak Z_{s^{-1}}$ to be pairwise distinct and to avoid $\mathcal B'$. The edges $e_1=\{X_r,\allowbreak Y_{w^{-1}c^{-1}},\allowbreak Z_v\}$ and $e_2=\{X_{v^{-1}b^{-1}},\allowbreak Y_u,\allowbreak Z_{s^{-1}}\}$ must lie outside $F$. When $V_e\neq\varnothing$, we require the same of $e_3=\{X_a,\allowbreak Y_u,\allowbreak Z_{u^{-1}a^{-1}}\}$.

Indeed, the requirements on the switching elements exclude at most $4\eta n^3+O(n^2)$ triples. Each of the eight vertex labels takes a prescribed value for at most $n^2$ triples, and equality of two labels in the same class determines one parameter in terms of the others. Thus the forbidden vertices and possible collisions exclude at most $O(\delta n^3+n^2)$ triples. By the definitions of $r,s$, we have $e_1,e_2\in E(H)$ and, when $V_e\neq\varnothing$, $e_3\in E(H)$. Since $e_1$ and $e_2$ are determined injectively by $(v,w)$ and $(v,u)$, respectively, and $e_3$, when required, is determined injectively by $u$ and contains the fixed vertex $X_a$, the bounds $|F|\leqslant\kappa n^2$ and $\Delta(F)\leqslant\kappa n$ imply that the edge requirements exclude at most $3\kappa n^3$ further triples. By the hierarchy of constants, the total number of excluded triples is less than $\eps^3n^3/4$.

By Lemma~\ref{ABS:lem:short-switch}, choose a set $B_0$ of size at most $N'$ such that both $H'[B_0\cup U_g]$ and $H'[B_0\cup W_g]$ have perfect matchings. For each $J$ with $v_J\notin V_e$, Lemma~\ref{ABS:lem:short-switch} also gives a set $B_J$ of size at most $N'$ such that both $H'[B_J\cup P_J^*]$ and $H'[B_J\cup P_J]$ have perfect matchings. We choose these sets successively, avoiding $\mathcal B'$, the eight vertices chosen above and all sets already chosen at this step. Since at most $2\delta n$ vertices are forbidden at each step, these choices are possible.

Put $R_e=B_0\cup U_g\cup P_X\cup P_Y\cup P_Z\cup\bigcup_{v_J\notin V_e}B_J$. Then $R_e$ is disjoint from $\mathcal B'$ and $|R_e\cup W_e|\leqslant4N'+14\leqslant N$.

To obtain a perfect matching of $H'[R_e\cup V_e]$, take a perfect matching of $H'[B_0\cup U_g]$ and, for each $J$ with $v_J\notin V_e$, a perfect matching of $H'[B_J\cup P_J]$. If $V_e\neq\varnothing$, also take $e_3$.

To obtain a perfect matching of $H'[R_e\cup W_e]$, take a perfect matching of $H'[B_0\cup W_g]$, the two edges $e_1,e_2$ and, for each $J$ with $v_J\notin V_e$, a perfect matching of $H'[B_J\cup P_J^*]$.

In both cases, the chosen matchings and edges are pairwise disjoint and cover precisely the required vertex set. Thus we obtain another set $R_e$ satisfying the conclusion. Repeating the construction gives at least $\eps' n$ pairwise disjoint choices for $R_e$.
\end{proof}

Next we will give some lemmas to prove Lemma \ref{ABS:lem:short-switch}. First, we use the following consequence of Lemma~\ref{G:lem:large-trios}.

\begin{lemma}\label{ABS:lem:emptybox}
Let $G$ be a finite group of order $n$ with least prime divisor $p$. Let $U,V,W\subseteq G$ be nonempty with $e_G\notin UVW$ and $|W|\geqslant\rho_p n$. Then $|U|+|V|\leqslant(2\rho_p-1)n$.
\end{lemma}

\begin{proof}
If $p\in\{2,3\}$, then $\rho_p=3/4$. Since $UV\cap W^{-1}=\varnothing$, we have $|U|,|V|\leqslant|UV|\leqslant n-|W|\leqslant n/4$. Thus $|U|+|V|\leqslant(2\rho_p-1)n$.

Suppose that $p\geqslant5$ and $|U|+|V|>(2\rho_p-1)n$. Then $\Delta_G(U,V,W)>(3\rho_p-2)n>n/p^2$. By Lemma~\ref{G:lem:large-trios}, $(U,V,W)$ is contained in a maximal critical subset trio $(U_1,U_2,U_3)$ such that $|U_1|+|U_2|+|U_3|=n+n/q$ and each $U_i$ is a union of cosets of a subgroup of index $q$, for some prime $q$ with $p\leqslant q<p^2$.

Put $k=\lceil2(q-1)/3\rceil$. Since $2q-2\leqslant3k\leqslant2q$ and $2k\geqslant q$, the definition of $\rho_q$ gives $q\rho_q-k=k(2q-3k+1)/(2(3k-q+1))>0$ and $(3k-q+1)(k-2q(1-\rho_q))=(3k-2q+2)(2k-q)\geqslant0$. Hence $q\rho_q>k$ and $k\geqslant2q(1-\rho_q)$. Since $\rho_q\leqslant\rho_p$, we have $|U_3|\geqslant|W|\geqslant\rho_q n>kn/q$. Thus $U_3$ contains at least $k+1$ cosets, and hence $|U|+|V|\leqslant|U_1|+|U_2|\leqslant n-kn/q\leqslant(2\rho_q-1)n\leqslant(2\rho_p-1)n$, a contradiction.
\end{proof}

For each $g\in G\setminus\{e_G\}$, define the \emph{common-link graph} $\Lambda_g=\Lambda_g(X,Y,Z)$ to be the bipartite graph with parts $L_g=X\cap gX$ and $R_g=Z^{-1}\cap gZ^{-1}$, regarded as disjoint copies. Join $u\in L_g$ and $v\in R_g$ if $u^{-1}v\in Y$.

A vertex $u\in L_g$ represents the two host vertices $X_u$ and $X_{g^{-1}u}$, while a vertex $v\in R_g$ represents $Z_{v^{-1}}$ and $Z_{v^{-1}g}$. Every edge $uv\in E(\Lambda_g)$ represents the host vertex $Y_{u^{-1}v}$ and gives the two edges $\{X_u,Y_{u^{-1}v},Z_{v^{-1}}\}$ and $\{X_{g^{-1}u},Y_{u^{-1}v},Z_{v^{-1}g}\}$ of $H$. Note that every host vertex in $G_X$ or $G_Z$ is represented by at most two vertices of $\Lambda_g$, and the edges representing any fixed host vertex in $G_Y$ form a matching.

We use paths in $\Lambda_g$ to construct the sets in Lemma~\ref{ABS:lem:short-switch}. For a path $P$ in $\Lambda_g$, let $\operatorname{supp}(P)$ consist of the host vertices represented by the internal vertices and edges of $P$. For example, if $P=rvus$ with $r,u\in L_g$ and $v,s\in R_g$, then $\operatorname{supp}(P)=\{X_u,X_{g^{-1}u},Z_{v^{-1}},Z_{v^{-1}g}\}\cup\{Y_{r^{-1}v},Y_{u^{-1}v},Y_{u^{-1}s}\}$.

We call $P$ \emph{host-distinct} if all host vertices represented by the vertices and edges of $P$, including those represented by its endvertices, are pairwise distinct. A family $\mathcal P$ of paths is host-distinct if every path in $\mathcal P$ is host-distinct and the sets $\operatorname{supp}(P)$, $P\in\mathcal P$, are pairwise disjoint. We say that $\mathcal P$ avoids $\mathcal B\subseteq V(H)$ if $\operatorname{supp}(P)\cap \mathcal B=\varnothing$ for every $P\in\mathcal P$.

\begin{lemma}
\label{ABS:lem:common-link-path}
Let $0<1/m\ll\nu\ll\tau\ll\eta\ll1$. Let $K\subseteq\Lambda_g$ be a bipartite graph with parts $U\subseteq L_g$ and $V\subseteq R_g$, each of size $m$. Suppose that $\delta(K)\geqslant\eta m$ and that $K$ is a bipartite robust $(\nu,\tau)$-expander with partitions $(U,V)$ and $(V,U)$. Let $\mathcal B\subseteq V(H)$ satisfy $|\mathcal B|\leqslant\nu^2m$, and let $r\in U$ and $s\in V$. Then $K$ contains a host-distinct family $\mathcal P$ of paths from $r$ to $s$ avoiding $\mathcal B$. The family satisfies $|\mathcal P|\geqslant\nu^3m$, and each path has at most $5/\nu$ vertices.
\end{lemma}

\begin{proof}
We construct $\mathcal P$ greedily, starting with $\mathcal P=\varnothing$. Suppose that $|\mathcal P|<\nu^3m$, and put $\mathcal B'=\mathcal B\cup\bigcup_{P\in\mathcal P}\operatorname{supp}(P)$. Since every $P\in\mathcal P$ has at most $5/\nu$ vertices, we have $|\mathcal B'|\leqslant\nu^2m+15\nu^3m/\nu=16\nu^2m$.

Let $\mathcal B^+$ be the union of $\mathcal B'$ and the four host vertices represented by $r$ and $s$. Let $W\subseteq V(K)\setminus\{r,s\}$ consist of the vertices representing a host vertex in $\mathcal B^+$, and let $K_0$ be the subgraph of $K$ consisting of the edges representing a host vertex in $\mathcal B'$. Since every host vertex in $G_X$ or $G_Z$ is represented by at most two vertices of $\Lambda_g$, we have $|W|\leqslant2|\mathcal B^+|\ll\nu m$. Since the edges representing any fixed host vertex in $G_Y$ form a matching, we have $\Delta(K_0)\leqslant|\mathcal B'|\ll\nu m$.

Extend $W$ to a set $W'\subseteq V(K)\setminus\{r,s\}$ such that $|W'\cap U|=|W'\cap V|$ and $|W'|\leqslant2|W|$. Put $U_0=U\setminus W'$, $V_0=V\setminus W'$ and $K_1=K[U_0,V_0]-E(K_0)$, and let $m_0=|U_0|=|V_0|$. Clearly, $\delta(K_1)\geqslant\eta m-|W'|-\Delta(K_0)\geqslant\eta m/2$.

We claim that $K_1$ is a bipartite robust $(\nu/3,2\tau)$-expander with partitions $(U_0,V_0)$ and $(V_0,U_0)$. Indeed, let $S$ be a subset of either part with $2\tau m_0\leqslant|S|\leqslant(1-2\tau)m_0$. Since $|W'|\ll\nu m$, we have $\tau m\leqslant|S|\leqslant(1-\tau)m$. Moreover, every vertex of $RN_{\nu,K}(S)\setminus W'$ has at least $\nu m-\Delta(K_0)\geqslant\nu m_0/3$ neighbours in $S$ in $K_1$. Hence $|RN_{\nu/3,K_1}(S)|\geqslant|RN_{\nu,K}(S)|-|W'|\geqslant|S|+\nu m-|W'|\geqslant|S|+\nu m_0/3$, proving the claim.

If $rs\in E(K_1)$, then $\operatorname{supp}(rs)=\{Y_{r^{-1}s}\}$ is disjoint from $\mathcal B'$, so we add $rs$ to $\mathcal P$ and repeat. We may therefore assume that $rs\notin E(K_1)$.

Call an $r,v$-path $Q$ in $K_1$ \emph{admissible} if it is host-distinct, $s\notin V(Q)$ and, whenever $vs\in E(K_1)$, the path $Qs$ is host-distinct. By the construction of $K_1$, every admissible path $Q$ satisfies $\operatorname{supp}(Q)\cap \mathcal B'=\varnothing$. Moreover, if $v\in N_{K_1}(s)$, then $\operatorname{supp}(Qs)\cap \mathcal B'=\varnothing$.

Put $t=\lceil4/\nu\rceil$. For each $i\in[t+2]$, let $S_i$ be the set of endvertices of admissible paths with exactly $i$ edges. Clearly, $S_1=N_{K_1}(r)$ and $|S_1|\geqslant\eta m/2\geqslant2\tau m_0$.

We first show that for every $i\in[t+1]$ and every admissible path $Q$ with $i$ edges and endvertex $v$, all but at most $40/\nu$ neighbours $w$ of $v$ in $K_1$ have the property that $Qw$ is admissible. Indeed, $Q$ has at most $t+2\leqslant5/\nu$ vertices, which represent at most $10/\nu$ host vertices in $G_X$ and $G_Z$. Each of these host vertices excludes at most two choices of $w$. Moreover, each host vertex represented by an edge of $Q$ excludes at most one choice of $w$ for which $vw$ represents that vertex and at most one choice of $w$ for which $ws$ represents that vertex. This excludes at most $10/\nu$ further choices of $w$. Whenever $ws\in E(K_1)$, the edges $vw$ and $ws$ represent distinct host vertices, since they share the vertex $w$ and $v\neq s$. Finally, by the construction of $K_1$, no vertex other than $r$ and $s$ represents any of the four host vertices represented by $r$ and $s$. We also exclude $s$ to obtain the desired bound.

Now fix $i\in[t+1]$ with $|S_i|\geqslant2\tau m_0$. Choose $S'_i\subseteq S_i$ with $|S'_i|=\min\{|S_i|,\lfloor(1-2\tau)m_0\rfloor\}$, and put $T_i=RN_{\nu/3,K_1}(S'_i)$. By the robust expansion of $K_1$, we have $|T_i|\geqslant|S'_i|+\nu m_0/3$. For each $v\in S'_i$, fix an admissible path $Q_v$ with $i$ edges ending at $v$. Every $w\in T_i\setminus S_{i+1}$ has at least $\nu m_0/3$ neighbours $v\in S'_i$, none of which gives an admissible path $Q_vw$. By the preceding bound, $|T_i\setminus S_{i+1}|\cdot\nu m_0/3\leqslant40|S'_i|/\nu$, so $|T_i\setminus S_{i+1}|\leqslant120/\nu^2$. Since $1/m\ll\nu$, it follows that $|S_{i+1}|\geqslant|S'_i|+\nu m_0/4$.

Thus, as long as $|S_i|\leqslant(1-2\tau)m_0$, we have $|S_{i+1}|\geqslant|S_i|+\nu m_0/4$. Once $|S_i|>(1-2\tau)m_0$, we also have $|S_{i+1}|>(1-2\tau)m_0$. Since $t\geqslant4/\nu$, both $S_{t+1}$ and $S_{t+2}$ have size greater than $(1-2\tau)m_0$.

Let $i$ be the even integer in $\{t+1,t+2\}$. Then $S_i\subseteq U_0$, and since $d_{K_1}(s)\geqslant\eta m/2>2\tau m_0$, we have $S_i\cap N_{K_1}(s)\neq\varnothing$. Choose $v$ in this intersection and let $Q$ be an admissible path with $i$ edges ending at $v$. By admissibility, $P=Qs$ is a host-distinct $r,s$-path with $\operatorname{supp}(P)\cap \mathcal B'=\varnothing$ and at most $t+4\leqslant5/\nu$ vertices.

We add $P$ to $\mathcal P$ and repeat. By the definition of $\mathcal B'$, the family $\mathcal P$ remains host-distinct and avoids $\mathcal B$ at each step. Continuing until $|\mathcal P|\geqslant\nu^3m$ completes the proof.
\end{proof}

We next prove that the common-link graphs contain robust expanders under each of the two density hypotheses. 

\begin{lemma}
\label{ABS:lem:robust-common-link}
Let $0<1/n\ll\nu\ll\tau\ll\eta\ll\eps\ll1$. Suppose that $|X|,|Y|,|Z|\geqslant(\rho_p+\eps)n$. Then, for each $g\in G\setminus\{e_G\}$, any two distinct vertices of $\Lambda_g$ lie in a balanced induced subgraph $K=\Lambda_g[L_g^*,R_g^*]$ with $\delta(K)\geqslant\eta n$ such that $K$ is a bipartite robust $(\nu,\tau)$-expander with partitions $(L_g^*,R_g^*)$ and $(R_g^*,L_g^*)$.
\end{lemma}

\begin{proof}
By the pigeonhole principle, $|L_g|,|R_g|\geqslant(2\rho_p+2\eps-1)n$. For every $u\in L_g$, we have $N_{\Lambda_g}(u)=R_g\cap uY$, and hence $d_{\Lambda_g}(u)\geqslant|R_g|+|Y|-n\geqslant(3\rho_p+3\eps-2)n\geqslant3\eps n$. The same bound holds for vertices of $R_g$.

Fix the two prescribed vertices, and put $m=(2\rho_p-1+\eps)n$. Choose uniformly random $m$-subsets $L_g^*\subseteq L_g$ and $R_g^*\subseteq R_g$, retaining each prescribed vertex in its part, and put $K=\Lambda_g[L_g^*,R_g^*]$. For a fixed $u\in L_g$, the random variable $|N_{\Lambda_g}(u)\cap R_g^*|$ is a hypergeometric random variable plus the number of its neighbours among the prescribed vertices in $R_g$. Its expectation is at least $(3\eps n-2)(m-2)/n\geqslant\eps n/2$. The same estimate holds for vertices of $R_g$. By Lemma~\ref{TOOL:lem:hoeffding} and a union bound, we can choose $L_g^*,R_g^*$ so that $\delta(K)\geqslant\eta n$.

Suppose that $K$ is not a bipartite robust $(\nu,\tau)$-expander with partition $(L_g^*,R_g^*)$. Then there is a set $U\subseteq L_g^*$ with $\tau m\leqslant|U|\leqslant(1-\tau)m$ such that $|RN_{\nu,K}(U)|<|U|+\nu m$. Then $e_K(U,W)<\nu m|W|\leqslant\nu n^2$, $|U|+|W|>(1-\nu)m$ and $|U|,|W|\geqslant(\tau-\nu)m$ where $W=R_g^*\setminus RN_{\nu,K}(U)$.

Every edge between $U$ and $W$ corresponds to a solution of $u^{-1}wy^{-1}=e_G$ with $u\in U$, $w\in W$ and $y\in Y$. By Lemma~\ref{TOOL:thm:removal}, we may delete at most $\tau^2n$ elements from each of $U$, $W$ and $Y$ to obtain subsets $U'\subseteq U$, $W'\subseteq W$ and $Y'\subseteq Y$ such that $e_G\notin(U')^{-1}W'(Y')^{-1}$. Since $|U|,|W|\geqslant(\tau-\nu)m>\tau^2n$, both $U'$ and $W'$ are nonempty. Moreover, $|Y'|\geqslant(\rho_p+\eps-\tau^2)n\geqslant\rho_pn$ and $|U'|+|W'|>(1-\nu)m-2\tau^2n>(2\rho_p-1)n$, contradicting Lemma~\ref{ABS:lem:emptybox}.

Thus $K$ is a bipartite robust $(\nu,\tau)$-expander with partition $(L_g^*,R_g^*)$. A similar argument shows that $K$ is also a bipartite robust $(\nu,\tau)$-expander with partition $(R_g^*,L_g^*)$.
\end{proof}

\begin{lemma}
\label{ABS:lem:quasi-common-link}
Let $0<1/n\ll1/C\ll\nu\ll\tau\ll\eta\ll\eps\ll1$. Suppose that $|X|,|Y|,|Z|\geqslant(1/2+\eps)n$ and $D(G)\geqslant C$. For any $r\in X$ and $s\in Z^{-1}$, all but at most $\eta n$ compatible elements $g$ admit an induced subgraph $K_g=\Lambda_g[L_g^*,R_g^*]$ containing $r$ and $s$ such that $|L_g^*|=|R_g^*|=\eps n$, $\delta(K_g)\geqslant\eta n$ and $K_g$ is a bipartite robust $(\nu,\tau)$-expander with partitions $(L_g^*,R_g^*)$ and $(R_g^*,L_g^*)$.
\end{lemma}

\begin{proof}
Fix $r\in X$ and $s\in Z^{-1}$. For every compatible $g$, we have $d_{\Lambda_g}(r)=|Z^{-1}\cap rY\cap gZ^{-1}|$ and $d_{\Lambda_g}(s)=|X\cap sY^{-1}\cap gX|$. Since $|Z^{-1}\cap rY|,|X\cap sY^{-1}|\geqslant2\eps n$, Lemma~\ref{G:lem:quasirandom-intersection} shows that all but at most $\eta n/4$ compatible elements $g$ satisfy $d_{\Lambda_g}(r)\geqslant\eps n/2$, and all but at most $\eta n/4$ satisfy $d_{\Lambda_g}(s)\geqslant\eps n/2$. Fix a compatible $g$ satisfying both inequalities.

The pigeonhole principle gives $|L_g|,|R_g|\geqslant2\eps n$. Let $L_g'$ consist of the vertices $u\in L_g$ with $d_{\Lambda_g}(u)\geqslant\eps n/2$, and define $R_g'$ similarly. Since $d_{\Lambda_g}(u)=|R_g\cap uY|$ for $u\in L_g$ and $d_{\Lambda_g}(v)=|L_g\cap vY^{-1}|$ for $v\in R_g$, another application of Lemma~\ref{G:lem:quasirandom-intersection} gives $|L_g\setminus L_g'|,|R_g\setminus R_g'|\leqslant\eta n/4$. Thus $r\in L_g'$, $s\in R_g'$, and $\delta(\Lambda_g[L_g',R_g'])\geqslant\eps n/3$.

Put $m=\eps n$. Choose uniformly random $m$-subsets $L_g^*\subseteq L_g'$ and $R_g^*\subseteq R_g'$, conditioned on $r\in L_g^*$ and $s\in R_g^*$, and put $K_g=\Lambda_g[L_g^*,R_g^*]$. For a fixed $u\in L_g'$, the set $R_g^*\setminus\{s\}$ is a uniformly random $(m-1)$-subset of $R_g'\setminus\{s\}$. Hence $|N_{\Lambda_g}(u)\cap R_g^*|$ is the sum of a hypergeometric random variable and a number in $\{0,1\}$, with expectation at least $(\eps n/3-1)(m-1)/n\geqslant\eps^2n/4$. The same estimate holds for vertices of $R_g'$. By Lemma~\ref{TOOL:lem:hoeffding} and a union bound, we can choose $L_g^*,R_g^*$ so that $\delta(K_g)\geqslant\eta n$.

Let $U\subseteq L_g^*$ satisfy $\tau m\leqslant|U|\leqslant(1-\tau)m$. By Lemma~\ref{G:lem:quasirandom-intersection}, all but at most $\tau m/4$ elements $w\in G$ satisfy $|U\cap wY^{-1}|\geqslant|U|/4\geqslant\nu m$. Hence $|RN_{\nu,K_g}(U)|\geqslant m-\tau m/4\geqslant|U|+\nu m$. Similarly, for every $W\subseteq R_g^*$ with $\tau m\leqslant|W|\leqslant(1-\tau)m$, we have $|RN_{\nu,K_g}(W)|\geqslant|W|+\nu m$. Thus $K_g$ is a bipartite robust $(\nu,\tau)$-expander with partitions $(L_g^*,R_g^*)$ and $(R_g^*,L_g^*)$. Therefore, at most $\eta n$ compatible elements $g$ fail the required property.
\end{proof}

\begin{proof}[\textbf{Proof of Lemma~\ref{ABS:lem:short-switch}}]
Choose $1/C\ll\nu\ll\tau\ll\eta$. We first show how a host-distinct path in $\Lambda_g$ gives the two required perfect matchings. Fix an element $g$ compatible with $(r,s)$. For each edge $e=uv\in E(\Lambda_g)$ with $u\in L_g$ and $v\in R_g$, write $e^0=\{X_u,Y_{u^{-1}v},Z_{v^{-1}}\}$ and $e^1=\{X_{g^{-1}u},Y_{u^{-1}v},Z_{v^{-1}g}\}$ for the two corresponding edges of $H$.

Let $P$ be a host-distinct $r,s$-path in $\Lambda_g$ with edges $e_1,\ldots,e_{2q-1}$ in order from $r$ to $s$, and put $R=\operatorname{supp}(P)$. Since $P$ is host-distinct, $R\cap(U_g\cup W_g)=\varnothing$. Moreover, $P$ has $2q-2$ internal vertices and $2q-1$ edges, so $|R|=2(2q-2)+(2q-1)=6q-5$.

Put $M_U=\{e_{2i-1}^0:i\in[q]\}\cup\{e_{2i}^1:i\in[q-1]\}$ and $M_W=\{e_{2i-1}^1:i\in[q]\}\cup\{e_{2i}^0:i\in[q-1]\}$. Since the two edges of $P$ incident with each internal vertex have indices of opposite parity, each of $M_U$ and $M_W$ covers both host vertices represented by that vertex exactly once. Moreover, each host vertex represented by an edge of $P$ is covered exactly once by each of $M_U$ and $M_W$. Since the first and last edges of $P$ both have odd indices, $M_U$ covers $X_r$ and $Z_{s^{-1}}$, while $M_W$ covers $X_{g^{-1}r}$ and $Z_{s^{-1}g}$. Thus $M_U$ and $M_W$ are perfect matchings of $H[R\cup U_g]$ and $H[R\cup W_g]$, respectively.

We next find many such paths for which both perfect matchings lie in $H-F$. Apply Lemma~\ref{ABS:lem:robust-common-link} under the general density hypothesis and Lemma~\ref{ABS:lem:quasi-common-link} under the quasirandom density hypothesis, with $(4\nu,\tau/2)$ in place of $(\nu,\tau)$. In either case, all but at most $\eta n$ compatible elements $g$ admit a balanced induced subgraph $K=\Lambda_g[L_g^*,R_g^*]$ containing $r$ and $s$ such that $\delta(K)\geqslant\eta n$ and $K$ is a bipartite robust $(4\nu,\tau/2)$-expander with partitions $(L_g^*,R_g^*)$ and $(R_g^*,L_g^*)$. Fix such a $g$ and $K$, and put $m=|L_g^*|=|R_g^*|$.

Let $K'$ be obtained from $K$ by deleting every edge $e$ for which $e^0\in F$ or $e^1\in F$. Each vertex of $K$ represents two host vertices, and distinct edges incident with it give distinct edges of $H$ at each of these host vertices. Since $\Delta(F)\leqslant\kappa n$, every vertex of $K$ loses at most $2\kappa n$ neighbours. Hence $\delta(K')\geqslant\eta n-2\kappa n\geqslant\eta n/2$. Moreover, since $m\geqslant\eta n$ and $2\kappa n\leqslant2\nu m$, we have $RN_{4\nu,K}(S)\subseteq RN_{2\nu,K'}(S)$ for every subset $S$ of either part. Thus $K'$ is a bipartite robust $(2\nu,\tau/2)$-expander with partitions $(L_g^*,R_g^*)$ and $(R_g^*,L_g^*)$.

Now let $\mathcal B\subseteq V(H)$ with $|\mathcal B|\leqslant\kappa n$. Since $m\geqslant\eta n$, we have $|\mathcal B|\leqslant\nu^2m$ and $\nu^3m\geqslant\zeta n$. Applying Lemma~\ref{ABS:lem:common-link-path} to $K'$ with $(2\nu,\tau/2,\eta/2)$
in place of $(\nu,\tau,\eta)$, we obtain a host-distinct family $\mathcal P$ of paths from $r$ to $s$ avoiding $\mathcal B$. Here $|\mathcal P|\geqslant\zeta n$, and each path has at most $5/\nu$ vertices.

For each $P\in\mathcal P$, put $R_P=\operatorname{supp}(P)$. Since $\mathcal P$ is host-distinct and avoids $\mathcal B$, the sets $R_P$, $P\in\mathcal P$, are pairwise disjoint subsets of $V(H)\setminus(\mathcal B\cup U_g\cup W_g)$, each of size at most $15/\nu\leqslant N'$. By the construction of $K'$, the two perfect matchings constructed above lie in $H-F$. Hence both $(H-F)[R_P\cup U_g]$ and $(H-F)[R_P\cup W_g]$ have perfect matchings for every $P\in\mathcal P$, as required.
\end{proof}

\section{An absorber for all small balanced zero-charge triples}\label{ST:sec:tokens}

In this section we prove Lemma~\ref{MAIN:lem:absorption}. We use the flexibility provided by Lemma~\ref{SIM:thm:private} to construct a single absorber for all sufficiently small balanced zero-charge triples disjoint from it. The key is to choose partner pairs so that we can regroup the unused pairs after absorbing any such triple.

\subsection{Partner edges and partner pairs}

For $(s,t)\in G^2$, define a bijection $P_{s,t}$ of $V(H_G)$ by $P_{s,t}(X_x)=Z_{t^{-1}x^{-1}}$, $P_{s,t}(Y_y)=Y_{s^{-1}y^{-1}t}$ and $P_{s,t}(Z_z)=X_{z^{-1}s}$. If $e=\{X_x,Y_y,Z_z\}\in E(H_G)$, then $P_{s,t}(e)=\{X_{z^{-1}s},Y_{s^{-1}y^{-1}t},Z_{t^{-1}x^{-1}}\}$ is also an edge of $H_G$, since $(z^{-1}s)(s^{-1}y^{-1}t)(t^{-1}x^{-1})=(xyz)^{-1}=e_G$. For $e\in E(H)$, call $P_{s,t}(e)$ a \emph{partner edge} of $e$ if $P_{s,t}(e)\in E(H)$.

For $v\in V(H)$ with $P_{s,t}(v)\in V(H)\setminus\{v\}$, call the ordered pair $P_{s,t}[v]=(v,P_{s,t}(v))$ an \emph{$H$-partner pair}. The pair has type $J\in\{X,Y,Z\}$ if $v\in G_J$. Disjointness of pairs refers to their endvertices. If $e$ and its partner edge are disjoint, their six vertices are partitioned into one pair of each type. The sums in $G^{\ab}$ of the two endvertex labels are $-\bar t$, $\bar t-\bar s$ and $\bar s$ for pairs of types $X,Y,Z$, respectively. Consequently, the endvertices of any three disjoint partner pairs of distinct types with the same parameters form a balanced zero-charge triple of size $2$.

\begin{lemma}
\label{ST:thm:palette}
Let $0<1/n\ll1/\ell\ll\eps\ll1$, where $\ell$ is an integer. Suppose that $|X|,|Y|,|Z|\geqslant(1/2+\eps)n$. There exist distinct pairs $(s_i,t_i)\in G^2$, $i\in[\ell]$, with the following properties. Write $P_i=P_{s_i,t_i}$ and let $\mathcal P_{i,J}$ be the family of all $H$-partner pairs $P_i[v]$ of type $J$. Then $|\mathcal P_{i,J}|\geqslant\eps n$ for every $i\in[\ell]$ and $J\in\{X,Y,Z\}$. Moreover, all but at most $n^2/\ell$ edges $e\in E(H)$ admit a set $I_e\subseteq[\ell]$ of size at least $\eps\ell/4$ such that $e$ and the edges $P_i(e)$ for $i\in I_e$ are pairwise disjoint edges of $H$. We call an edge admitting such a set $I_e$ \emph{good}.
\end{lemma}

\begin{proof}
Since $y=s^{-1}y^{-1}t$ if and only if $t=ysy$, there are exactly $n^2$ triples $(s,t,y)\in G^3$ satisfying this equation. Hence all but at most $n/\eps$ pairs $(s,t)\in G^2$ satisfy $|\{y\in G:y=s^{-1}y^{-1}t\}|\leqslant\eps n$. Let $\Omega$ be the set of all such pairs.

Choose $\ell$ pairs $(s_i,t_i)$ independently and uniformly from $\Omega$, and put $P_i=P_{s_i,t_i}$ for every $i\in[\ell]$. By the pigeonhole principle, $|\mathcal P_{i,X}|=|X\cap Z^{-1}t_i^{-1}|\geqslant2\eps n$ and $|\mathcal P_{i,Z}|=|Z\cap s_iX^{-1}|\geqslant2\eps n$. Moreover, since $(s_i,t_i)\in\Omega$, we have $|\mathcal P_{i,Y}|\geqslant|Y\cap t_iY^{-1}s_i^{-1}|-\eps n\geqslant\eps n$.

Fix $e=\{X_x,Y_y,Z_z\}\in E(H)$. Every vertex in $G_X\cap V(H)$ lies in at least $|Y|+|Z|-n\geqslant2\eps n$ edges of $H$, so $e(H)\geqslant\eps n^2$. For every edge $\{X_a,Y_b,Z_c\}\in E(H)$, there is a unique pair $(s,t)\in G^2$ such that $P_{s,t}(e)=\{X_a,Y_b,Z_c\}$, namely $s=za$ and $t=x^{-1}c^{-1}$. Since at most $3n$ edges of $H$ meet $e$ and at most $n/\eps$ pairs lie outside $\Omega$, we have $\mathbb{P}(P_i(e)\in E(H),\,P_i(e)\cap e=\varnothing)\geqslant(\eps n^2-3n-n/\eps)/n^2\geqslant\eps/2$.

Let $\widehat I_e=\{i\in[\ell]:P_i(e)\in E(H),\,P_i(e)\cap e=\varnothing\}$. Since the choices for different indices are independent and $\mathbb{E}(|\widehat I_e|)\geqslant\eps\ell/2$, Theorem~\ref{TOOL:thm:concentration} gives $\mathbb{P}(|\widehat I_e|<\eps\ell/4)\leqslant2e^{-\eps\ell/24}$.

For every $v\in V(H_G)$, at most $n$ pairs $(s,t)\in G^2$ satisfy $v\in P_{s,t}(e)$. Since $|\Omega|\geqslant n^2-n/\eps\geqslant n^2/2$, for any two distinct indices $i,j\in[\ell]$, we have $\mathbb{P}(P_i(e)\cap P_j(e)\neq\varnothing)\leqslant3n/|\Omega|\leqslant6/n$. If $|\widehat I_e|\geqslant\eps\ell/4$ and the edges $P_i(e)$ for $i\in\widehat I_e$ are pairwise disjoint, we may take $I_e=\widehat I_e$. Hence, by a union bound, the probability that $e$ is not good is at most $2e^{-\eps\ell/24}+\frac{6}{n}\binom{\ell}{2}\leqslant1/\ell^2$.

Let $T$ be the number of edges of $H$ that are not good. Then $\mathbb{E}(T)\leqslant e(H)/\ell^2\leqslant n^2/\ell^2$. By Markov's inequality, $\mathbb{P}(T>n^2/\ell)\leqslant1/\ell$. Moreover, the probability that two chosen parameter pairs coincide is at most $\binom{\ell}{2}/|\Omega|=o(1)$. Thus all the required properties hold simultaneously with positive probability.
\end{proof}
\subsection{Selecting balanced families of partner pairs}

Fix the pairs $(s_i,t_i)$ and the families $\mathcal P_{i,J}$ given by Lemma~\ref{ST:thm:palette}, and fix a set $I_e$ as in that lemma for each good edge $e$. For a collection $\mathcal D=(\mathcal D_{i,J})$ with $\mathcal D_{i,J}\subseteq\mathcal P_{i,J}$, write $V(\mathcal D)$ for the union of the endvertices of pairs. We call $\mathcal D$ balanced if $|\mathcal D_{i,X}|=|\mathcal D_{i,Y}|=|\mathcal D_{i,Z}|$ for any $i\in[\ell]$.

\begin{lemma}
\label{ABS:lem:selection}
Let $0<1/n\ll\xi\ll\beta\ll1/\ell\ll\kappa\ll\eps^{\prime\prime}\ll\eps^\prime\ll1/N\ll1/C\ll\eps\ll1$, where $\ell$ is an integer. There exists a collection $\mathcal Q^0=(\mathcal Q^0_{i,J})$ of subfamilies $\mathcal Q^0_{i,J}\subseteq\mathcal P_{i,J}$, each of size at most $\beta n$, such that all their pairs are vertex-disjoint and the following holds. For every balanced zero-charge triple $\mathcal S\subseteq V(H)\setminus V(\mathcal Q^0)$ of size at most $\xi n$, there is a balanced collection $\mathcal D=(\mathcal D_{i,J})$ with $\mathcal D_{i,J}\subseteq\mathcal Q^0_{i,J}$ for every $i,J$ such that $V(\mathcal D)$ absorbs $\mathcal S$ in $H$.
\end{lemma}

\begin{proof}
Let $F$ consist of the edges of $H$ that are not good, put $\mathcal B_0=\{v\in V(H):d_F(v)>\kappa n\}$ and let $F'$ consist of the edges of $F$ disjoint from $\mathcal B_0$. Since $|F|\leqslant n^2/\ell$, we have $|\mathcal B_0|\leqslant3|F|/(\kappa n)\leqslant3n/(\kappa\ell)\leqslant\kappa n$. Moreover, $\Delta(F')\leqslant\kappa n$, and every edge of $H-F'$ disjoint from $\mathcal B_0$ is good.

Independently for each vertex of $H$, assign it one of the $2\ell$ marks $(i,+),(i,-)$, $i\in[\ell]$, each with probability $\beta$, and leave it unassigned with the remaining probability. Retain a pair $P_i[v]\in\mathcal P_{i,J}$ in $\mathcal Q^0_{i,J}$ if $v$ is assigned $(i,+)$ and $P_i(v)$ is assigned $(i,-)$. The retained pairs are vertex-disjoint. Indeed, two retained pairs sharing a vertex must have the same index and use that vertex in the same position, so they coincide by the injectivity of $P_i$. For each $i,J$, we have $\mathbb{E}(|\mathcal Q^0_{i,J}|)\leqslant\beta^2n$. Markov's inequality and a union bound show that the probability that some $\mathcal Q^0_{i,J}$ has more than $\beta n$ members is at most $3\ell\beta$.

We now prepare the choices for each form in Remark~\ref{SIM:rem:polynomial-families} independently of the random assignments. Apply that remark with $\mathcal B_0$ and $F'$ in place of $\mathcal B$ and $F$, respectively. For each of the $O(n^6)$ forms, fix a family $\mathcal C$ of at least $2\eps^{\prime\prime}n$ pairwise disjoint sets, together with the corresponding replacement pairs and perfect matchings. Each $R\in\mathcal C$ avoids $\mathcal B_0$, has at most $N$ vertices and comes with a perfect matching $M_R$ of $(H-F')[R]$. We claim that at least $\beta n$ members $R$ of $\mathcal C$ can be enlarged by adding a partner edge for each edge of $M_R$ so that the resulting sets are pairwise disjoint.

Suppose that fewer than $\beta n$ enlarged sets have been chosen for the current form, and let $B$ be their union. Each enlarged set has at most $2N$ vertices, so $|B|\leqslant2N\beta n$. Put $B^*=B\cup\bigcup_{i\in[\ell]}P_i^{-1}(B)$. Since $|B^*|\leqslant2N(\ell+1)\beta n<\eps^{\prime\prime}n$ and the members of $\mathcal C$ are pairwise disjoint, we can choose $R\in\mathcal C$ disjoint from $B^*$.

Every edge $e\in M_R$ lies outside $F'$ and avoids $\mathcal B_0$, so it is good. Choose $i(e)\in I_e$ such that $P_{i(e)}(e)$ avoids $R$, all vertices prescribed by the form and all partner edges already chosen for $M_R$. There are at most $2N+6$ forbidden vertices. Since the edges $P_i(e)$, $i\in I_e$, are pairwise disjoint, each forbidden vertex excludes at most one index. Thus the choices can be made successively, since $|I_e|\geqslant\eps\ell/4>2N+6$.

Put $U_R=R\cup\bigcup_{e\in M_R}P_{i(e)}(e)$. The chosen partner edges are pairwise disjoint and disjoint from $R$, so $|U_R|\leqslant2N$. The pairs $P_{i(e)}[v]$, where $e\in M_R$ and $v\in e$, partition $U_R$, with one pair of each type for every edge of $M_R$ at its chosen index. Since $R$ avoids $P_i^{-1}(B)$ for every $i\in[\ell]$, all the chosen partner edges avoid $B$. Hence $U_R$ is disjoint from the enlarged sets chosen earlier, proving the claim.

For each form, fix at least $\beta n$ such enlarged sets and their assigned partner pairs before making the random assignments. Since the assigned pairs partition $U_R$, the probability that all of them are retained is $\beta^{|U_R|}\geqslant\beta^{2N}$. For a fixed form these events are independent, so the expected number of enlarged sets whose assigned pairs are all retained is at least $\beta^{2N+1}n$. By Theorem~\ref{TOOL:thm:concentration}, the probability that fewer than $\beta^{2N+1}n/2$ such sets remain is at most $2e^{-\beta^{2N+1}n/12}$. A union bound over the $O(n^6)$ forms shows that, with probability at least $1-3\ell\beta-o(1)>0$, every form has at least $\beta^{2N+1}n/2$ such choices and $|\mathcal Q^0_{i,J}|\leqslant\beta n$ for all $i,J$. Fix such an outcome.

Let $\mathcal S\subseteq V(H)\setminus V(\mathcal Q^0)$ be a balanced zero-charge triple of size $t\leqslant\xi n$. If $t=0$, take every $\mathcal D_{i,J}$ empty. Otherwise, Lemma~\ref{SIM:lem:equations} gives a formal absorber $\mathcal R_0$ of size $r\leqslant2t+O(\log n)\leqslant3\xi n$ with perfect matchings satisfying the hypotheses of Lemma~\ref{SIM:thm:private}. We follow the construction in the proof of that lemma, choosing at each step an enlarged set of the required form whose assigned pairs are all retained. We keep the corresponding replacement pairs for subsequent steps. For each $k\in[2r+t]$, let $R_k$ denote the set $R$ whose enlargement $U_R$ is chosen at step $k$, and write $M_k=M_{R_k}$ and $U_k=U_{R_k}$. Every such enlarged set lies in $V(\mathcal Q^0)$ and hence avoids $\mathcal S$. Since $\xi\ll\beta\ll1/N$, the enlarged sets chosen in all $2r+t$ steps together use at most $2N(2r+t)\leqslant14N\xi n<\beta^{2N+1}n/2$ vertices. Thus the vertices used at earlier steps cannot meet all the pairwise disjoint choices for the current form, and we can choose the enlarged sets to be pairwise disjoint.

Put $\mathcal R=\bigcup_{k\in[2r+t]}R_k$ and $\mathcal U=\bigcup_{k\in[2r+t]}U_k$. By the proof of Lemma~\ref{SIM:thm:private}, the sets $R_k$ and their corresponding replacement pairs yield perfect matchings of $(H-F')[\mathcal R]$ and $(H-F')[\mathcal R\cup\mathcal S]$. The chosen partner edges form a perfect matching of $H[\mathcal U\setminus\mathcal R]$. Adding these edges to each of the two matchings gives perfect matchings of $H[\mathcal U]$ and $H[\mathcal U\cup\mathcal S]$, respectively. Hence $\mathcal U$ absorbs $\mathcal S$.

For each $i\in[\ell]$ and $J\in\{X,Y,Z\}$, let $\mathcal D_{i,J}$ consist of the assigned partner pairs of index $i$ and type $J$ in the chosen enlarged sets. Then $V(\mathcal D)=\mathcal U$ and $\mathcal D_{i,J}\subseteq\mathcal Q^0_{i,J}$. For each $k\in[2r+t]$, every edge $e\in M_k$ contributes one pair of each type at index $i(e)$, so $\mathcal D$ is balanced. This proves the lemma.
\end{proof}

\subsection{Completing the absorbing triple}

It remains to cover the unused partner pairs. For each $\mathcal S$ as in Lemma~\ref{ABS:lem:selection}, the collection $\mathcal D$ provided by that lemma contains equally many pairs of each type at every index. This allows us to use two copies of the bipartite graph in Lemma~\ref{TOOL:lem:template} to cover the remaining pairs.

\begin{proof}[\textbf{Proof of Lemma~\ref{MAIN:lem:absorption}}]
Choose the constants and the integer $\ell$ so that $0<1/n\ll\xi\ll\beta\ll1/\ell\ll\kappa\ll\eps^{\prime\prime}\ll\eps^\prime\ll1/N\ll\alpha\ll1/C\ll\eps\ll1$. Apply Lemma~\ref{ST:thm:palette} to obtain the families $\mathcal P_{i,J}$ and then Lemma~\ref{ABS:lem:selection} to obtain the subfamilies $\mathcal Q^0_{i,J}$.

Choose an integer $m_0$ with $\beta n\leqslant m_0\leqslant2\beta n$. For each $i\in[\ell]$ and $J\in\{X,Y,Z\}$, extend $\mathcal Q^0_{i,J}$ to a family $\mathcal Q_{i,J}\subseteq\mathcal P_{i,J}$ of $7m_0$ pairs, keeping all pairs vertex-disjoint over all $i,J$. This is possible since at most $42\ell m_0$ vertices are occupied at any stage, each excludes at most two pairs in a given family, and $84\ell m_0\leqslant168\ell\beta n<\eps n\leqslant|\mathcal P_{i,J}|$. In each $\mathcal Q_{i,J}$ designate $2m_0$ pairs as flexible, including all members of $\mathcal Q^0_{i,J}$.

For each $i$, place a copy of the bipartite graph in Lemma~\ref{TOOL:lem:template} between $\mathcal Q_{i,X}$ and $\mathcal Q_{i,Y}$, and another between $\mathcal Q_{i,X}$ and $\mathcal Q_{i,Z}$, using the same $2m_0$ flexible vertices of $\mathcal Q_{i,X}$ in both copies and the designated flexible vertices in the other two parts. Let $T_i$ be the $3$-partite $3$-uniform hypergraph with these three parts, where $\{q_X,q_Y,q_Z\}$ is an edge if $q_Xq_Y$ and $q_Xq_Z$ are edges of the corresponding bipartite graphs. Then $e(T_i)\leqslant7m_0\cdot256^2$. If equally many flexible vertices, at most $m_0$, are deleted from each part, both remaining bipartite graphs have perfect matchings. Combining their two edges at each surviving vertex of $\mathcal Q_{i,X}$ gives a perfect matching of the remaining $T_i$.

For every edge $e\in E(T_i)$, let $\mathcal S_e$ be the balanced triple of size $2$ formed by the endvertices of its three partner pairs. Write these pairs as $P_i[X_a]$, $P_i[Y_b]$ and $P_i[Z_c]$. The six vertices can be ordered into two triples with label triples $(a,b,c)$ and $(c^{-1}s_i,s_i^{-1}b^{-1}t_i,t_i^{-1}a^{-1})$. Their products are $abc$ and $(abc)^{-1}$, respectively. Thus $\mathcal S_e$ has zero charge and satisfies the additional hypothesis of Lemma~\ref{SIM:lem:equations}. We may therefore choose a formal absorber of size $4$ for $\mathcal S_e$.

Choose an absorber $\mathcal R_e$ for each $\mathcal S_e$ successively. At each step, let $\mathcal B$ consist of all endvertices of the template pairs and all vertices of the absorbers chosen earlier. There are at most $7\cdot256^2\ell m_0$ template edges in total. Provided that each earlier absorber has at most $10N$ vertices, we have $|\mathcal B|\leqslant42\ell m_0+70\cdot256^2N\ell m_0\leqslant\kappa n$, since $m_0\leqslant2\beta n$ and $\beta\ll1/\ell\ll\kappa\ll1/N$. Applying Lemma~\ref{SIM:thm:private} with this $\mathcal B$, $F=\varnothing$, $r=4$ and $t=2$ gives an absorber $\mathcal R_e$ disjoint from $\mathcal B$ with at most $(2r+t)N=10N$ vertices.

Let $\mathcal A$ be the union of all endvertices of the template pairs and all the absorbers $\mathcal R_e$. By the same bound, $|\mathcal A|\leqslant\kappa n\leqslant\alpha n$.

Let $\mathcal S\subseteq V(H)\setminus\mathcal A$ be a balanced zero-charge triple of size at most $\xi n$. Since $V(\mathcal Q^0)\subseteq\mathcal A$, the choice of $\mathcal Q^0$ gives a balanced collection $\mathcal D$ with $\mathcal D_{i,J}\subseteq\mathcal Q^0_{i,J}$ such that $\mathcal U=V(\mathcal D)$ absorbs $\mathcal S$ in $H$. For each $i$, delete the pairs in $\mathcal D_{i,X},\mathcal D_{i,Y},\mathcal D_{i,Z}$ from $T_i$. We delete the same number of flexible vertices from each part, and this number is at most $|\mathcal Q^0_{i,X}|\leqslant\beta n\leqslant m_0$. Hence the remaining hypergraph has a perfect matching.

For each template edge $e$ in one of these matchings, use a perfect matching of $H[\mathcal R_e\cup\mathcal S_e]$. For every other template edge $e$, use a perfect matching of $H[\mathcal R_e]$. The chosen template edges partition the remaining partner pairs, and the absorbers $\mathcal R_e$ are pairwise disjoint and avoid all pair endvertices. Thus these matchings together cover precisely $\mathcal A\setminus\mathcal U$.

Since $\mathcal U$ absorbs $\mathcal S$, both $H[\mathcal U]$ and $H[\mathcal U\cup\mathcal S]$ have perfect matchings. Combining them in turn with the perfect matching of $H[\mathcal A\setminus\mathcal U]$ gives perfect matchings of $H[\mathcal A]$ and $H[\mathcal A\cup\mathcal S]$. In particular, $\mathcal A$ is balanced of size at most $\alpha n$ and absorbs every permitted $\mathcal S$, as required.
\end{proof}

\section{Applications and a concluding remark}\label{APP:sec:applications}

We apply our main theorems to complete partial transversals, extend complete mappings of Sylow $2$-subgroups and prove a variant of the K\'ezdy--Snevily conjecture in which both the set of addends and the set of sums are prescribed.

\subsection{Completion of partial transversals}\label{APP:subsec:completion}

For any fixed Latin square, a \emph{partial transversal} of length $k$ consists of $k$ cells in distinct rows and columns with distinct symbols. It is \emph{completable} if it lies in a transversal. The question of completing partial transversals in cyclic groups arose in the study of diagonally cyclic Latin squares. Gr\"uttm\"uller~\cite{Grutt2003} proved that every partial transversal of length two in the addition table of $\mathbb Z_n$ is completable when $n$ is odd. Cavenagh, H\"am\"al\"ainen and Nelson~\cite{CHN2009} proved the corresponding result for length three when $n$ is a prime greater than seven. Kuhl, McGinn and Schroeder~\cite{KMS2021} extended both results to abelian groups of odd order, giving a complete characterisation for $k=2,3$.

For general $k$, Kuhl, McGinn and Schroeder~\cite[Question~21]{KMS2021} asked whether there is a positive integer $d_k$ such that every partial transversal of length $k$ is completable in the addition table of every abelian Hall--Paige group of order at least $d_k$. The existence of such a threshold follows from the random Hall--Paige theorem of M\"uyesser and Pokrovskiy~\cite{MP} at density one. We determine the least such threshold $d_k$ asymptotically. Recall that $G$ is a Hall--Paige group if and only if $\sigma(G)=0$.

\begin{corollary}\label{APP:thm:completion}
Let $0<1/n\ll1/C\ll\eps\ll1$. Let $G$ be a group of order $n$, and let $p$ be the least prime divisor of $n$. Suppose that $T$ is a partial transversal in the multiplication table of $G$. If either $\sigma(G)=0$ and $|T|\leqslant(1-\rho_p-\eps)n$, or $D(G)\geqslant C$ and $|T|\leqslant(1/2-\eps)n$, then $T$ is completable.
\end{corollary}

\begin{proof}
Let $X,Y,Z$ be the sets of unused rows, columns and symbols, respectively, each of size $m=n-|T|$. In the first case, summing $xy=z$ over the cells of $T$ in $G^{\ab}$ gives $\sigma(X)+\sigma(Y)-\sigma(Z)=\sigma(G)=0$. Since $m\geqslant(\rho_p+\eps)n$, Theorem~\ref{FM:thm:main} gives a complete mapping of $(X,Y,Z)$. In the second case, $m\geqslant(1/2+\eps)n$, so Theorem~\ref{Q:thm:main} gives such a mapping. In either case, the resulting mapping completes $T$.
\end{proof}

Since $\rho_p\leqslant3/4$, Corollary~\ref{APP:thm:completion} gives a uniform bound of $(1/4-\eps)n$ for Hall--Paige groups. The next two propositions show that the constants $1/4$ for Hall--Paige groups and $1/2$ for sufficiently quasirandom groups are asymptotically sharp.

\begin{proposition}\label{APP:prop:quarter}
Let $n=4h$ for an integer $h\geqslant2$. There exists a Hall--Paige group $G$ of order $n$ whose addition table contains a non-completable partial transversal of length $n/4+1$.
\end{proposition}

\begin{proof}
Let $G=\mathbb Z_2\times\mathbb Z_{2h}$ and $H=\{0\}\times\mathbb Z_{2h}$. Obviously $G$ is a Hall--Paige group. For each cell $(x,y)$, either all three of $x,y,x+y$ lie in $H$ or exactly one does, since $[G:H]=2$. Thus, if $r$ cells of any transversal have both their row and column labels in $H$, counting occurrences of elements of $H$ gives $3r+(4h-r)=3|H|=6h$, so $r=h$.

Now take the cells $((0,i),(0,i))$ for $0\leqslant i<h$ together with $((0,h),(0,h+1))$. They lie in distinct rows and columns and have distinct symbols $(0,0),(0,2),\ldots,(0,2h-2)$ and $(0,1)$. These cells form a partial transversal of length $h+1=n/4+1$. Since all $h+1$ row labels and all $h+1$ column labels lie in $H$, this partial transversal cannot be completed.
\end{proof}

We will use the following result on group sequencings to prove the next proposition.

\begin{theorem}[{M\"uyesser and Pokrovskiy~\cite[Theorem~6.12]{MP}}]\label{APP:thm:sequencing}
Every sufficiently large nonabelian group $G$ admits an ordering $b_1=e_G,b_2,\ldots,b_n$ such that the partial products $b_1\cdots b_i$, $i\in[n]$, are pairwise distinct.
\end{theorem}

\begin{proposition}\label{APP:prop:half}
Let $G$ be a nonabelian group of sufficiently large order $n$. Then its multiplication table contains a non-completable partial transversal of length $\lceil n/2\rceil$.
\end{proposition}

\begin{proof}
Take $b_1,\ldots,b_n$ as in Theorem~\ref{APP:thm:sequencing} and put $g_i=b_1\cdots b_i$. The cells $(g_i,b_{i+1})$, $1\leqslant i<n$, have distinct symbols $g_{i+1}$ and form a partial transversal avoiding column $e_G$. Select those with odd $i$ and, if $n$ is odd, also the last cell. The row labels and symbols of these $\lceil n/2\rceil$ cells together cover $G$. Thus no cell $(g,e_G)$ can be added, since its symbol is $g$.
\end{proof}

For cyclic groups of odd order, Gr\"uttm\"uller~\cite{Grutt2004} proposed a more precise threshold. He conjectured that every partial transversal of length $k$ in the addition table of $\mathbb Z_n$ is completable whenever $n\geqslant3k-1$ or $n\in\{k,k+1\}$. He proved that this condition is necessary for $k\geqslant3$. The following corollary gives the predicted asymptotic threshold when the least prime divisor of $n$ is sufficiently large.

\begin{corollary}\label{APP:cor:grutt}
Let $0<1/n\ll1/p_0\ll\eps\ll1$. Suppose that the least prime divisor $p$ of $n$ satisfies $p\geqslant p_0$. Every partial transversal $T$ of length at most $(1/3-\eps)n$ in the addition table of $\mathbb Z_n$ is completable. 
\end{corollary}

\begin{proof}
Since $p\geqslant p_0>2$, $n$ is odd and hence $\sigma(\mathbb Z_n)=0$. For sufficiently large $p_0$, we have $\rho_p\leqslant2/3+1/(3p)\leqslant2/3+\eps/2$. Thus $|T|\leqslant(1/3-\eps)n\leqslant(1-\rho_p-\eps/2)n$. The result follows from Corollary~\ref{APP:thm:completion} with $\eps/2$ in place of $\eps$.
\end{proof}

\subsection{Extending complete mappings of Sylow $2$-subgroups}
\label{APP:subsec:sylow}

A complete mapping $\phi$ of a group $G$ is said to \emph{stabilize} a subgroup $H$ if $\phi(H)=H$. In this case, the restriction of $\phi$ to $H$ is a complete mapping of $H$. Motivated by the study of the parity of complete mappings, Yu, Feng and Liu~\cite{YuFengLiu2026} investigated the following problem.

\begin{problem}\label{APP:prob:sylow}
Does every finite Hall--Paige group admit a complete mapping stabilizing a Sylow $2$-subgroup?
\end{problem}

Yu, Feng and Liu~\cite{YuFengLiu2026} answered Problem~\ref{APP:prob:sylow} affirmatively for solvable Hall--Paige groups, alternating groups and certain sporadic simple groups, and showed that any minimal counterexample must be a simple group. Wang, Yu and Feng~\cite{WangYuFeng2026} subsequently established the result for Hall--Paige central quotients of special linear groups.

We answer Problem~\ref{APP:prob:sylow} affirmatively for all sufficiently large Hall--Paige groups using the following lemmas.

\begin{lemma}[\cite{Burnside1904}]\label{APP:thm:burnside}
If the order of a finite group $G$ is divisible by at most two distinct primes, then $G^{(r)}=\{e_G\}$ for some $r\geqslant0$, where $G^{(0)}=G$ and $G^{(i+1)}=[G^{(i)},G^{(i)}]$ for $i\geqslant0$.
\end{lemma}

\begin{lemma}[{\cite[Theorem~1.3]{YuFengLiu2026}}]
\label{APP:thm:sylow}
Every finite solvable Hall--Paige group admits a complete mapping stabilizing a Sylow $2$-subgroup.
\end{lemma}

\begin{corollary}
\label{APP:cor:sylow-extension}
For every Hall--Paige group $G$ of sufficiently large order, every complete mapping of a Sylow $2$-subgroup of $G$ extends to a complete mapping of $G$.
\end{corollary}

\begin{proof}
Let $P$ be a Sylow $2$-subgroup of $G$ and let $f$ be a complete mapping of $P$. We may assume that $P\neq G$. Since $[G:P]$ is odd, it is either three or at least five.

If $[G:P]=3$, then $|G|=3|P|$ and $|P|$ is a power of two. By Lemma~\ref{APP:thm:burnside}, $G^{(r)}=\{e_G\}$ for some $r\geqslant0$. Lemma~\ref{APP:thm:sylow} therefore gives a complete mapping of $G$ stabilizing a Sylow $2$-subgroup. By Sylow conjugacy, we may conjugate this mapping to obtain a complete mapping $\phi$ stabilizing $P$. Both $\phi$ and $x\mapsto x\phi(x)$ permute $P$ and hence also $G\setminus P$. Thus replacing $\phi$ on $P$ by $f$ gives the required extension.

If $[G:P]\geqslant5$, the cells $(x,f(x))$ for $x\in P$ form a partial transversal of length $|P|\leqslant |G|/5$. Let $p$ be the least prime divisor of $|G|$. Since $\sigma(G)=0$ and $\rho_p\leqslant3/4$, Corollary~\ref{APP:thm:completion} with a sufficiently small fixed $\eps<1/20$ gives a transversal containing these cells. The corresponding complete mapping of $G$ extends $f$.
\end{proof}

\subsection{Distinct sums in cyclic groups}
\label{APP:subsec:distinct-sums}

The K\'ezdy--Snevily conjecture states that for all integers $n$ and $k$ with $1\leqslant k<n$ and every sequence $x_1,\ldots,x_k\in\mathbb Z_n$ with repetitions allowed, there exists a permutation $\pi\in S_k$ such that $x_{\pi(i)}+i\not\equiv x_{\pi(j)}+j\pmod n$ for all $1\leqslant i<j\leqslant k$. K\'ezdy and Snevily~\cite{KezdySnevily2002} stated this conjecture and proved it when $2k\leqslant n+1$. For prime $n$ and $k<n$, Alon~\cite{Alon2000} had already proved that the addends can be any $k$ distinct elements of $\mathbb Z_n$.

In proving the Dasgupta--K\'arolyi--Serra--Szegedy conjecture, Hao and Ning~\cite{HaoNing2026} extended this result to all finite abelian groups of order $n>1$ when $k$ is smaller than the least prime divisor of $n$.

M\"uyesser and Pokrovskiy~\cite{MP} revisited the conjecture and observed that their results imply it for sufficiently large $k$ when the terms of the sequence are distinct. The conjecture was recently proved independently by Hou, Hu and Wang~\cite{HouHuWang2026} and by Di and Peng~\cite{DiPeng2026}.

\begin{theorem}[{\cite[Theorem~1.1]{HouHuWang2026}, \cite[Theorem~1]{DiPeng2026}}]
\label{APP:thm:kezdy-snevily}
Let $n\geqslant2$ and $1\leqslant k<n$. For every sequence $x_1,\ldots,x_k$ of elements of $\mathbb Z_n$, with repetitions allowed, there exists a permutation $\pi\in S_k$ such that the sums $x_{\pi(i)}+i$, $i\in[k]$, are pairwise distinct.
\end{theorem}

Arsovski~\cite{Arsovski2011} proved Snevily's conjecture~\cite{Snevily1999} that any two equal-sized subsets of an abelian group of odd order can be paired to give distinct sums. For sequences with sufficiently many distinct terms, we allow repetitions and prescribe both the set of addends and the set of sums. Write $\operatorname{supp}(\mathbf x)=\{x_i:i\in[k]\}$ for the support of $\mathbf x=(x_1,\ldots,x_k)$.

\begin{corollary}\label{APP:cor:distinct-sums}
Let $0<1/n\ll\eps\ll1$, and let $p$ be the least prime divisor of $n$. Suppose that $\mathbf x=(x_1,\ldots,x_k)$ is a sequence in $\mathbb Z_n$ with $|\operatorname{supp}(\mathbf x)|\geqslant(\rho_p+\eps)n$ and $1\leqslant k<n$. For any $k$-element sets $Y,Z\subseteq\mathbb Z_n$ satisfying $\sigma(Z)=\sum_{i=1}^k x_i+\sigma(Y)$,
there is an ordering $y_1,\ldots,y_k$ of $Y$ such that $\{x_i+y_i:i\in[k]\}=Z$.

In particular, for every $k$-element set $Y\subseteq\mathbb Z_n$, there is an ordering $y_1,\ldots,y_k$ of $Y$ such that the sums $x_i+y_i$, $i\in[k]$, are pairwise distinct.
\end{corollary}

\begin{proof}
We prove the first assertion by induction on $k-|\operatorname{supp}(\mathbf x)|$. If the $x_i$ are pairwise distinct, Theorem~\ref{FM:thm:main} gives a complete mapping $\phi$ of $(\operatorname{supp}(\mathbf x),Y,Z)$. Set $y_i=\phi(x_i)$ for each $i\in[k]$.

Otherwise, after relabelling, we may assume that $x_k=x_1$. Since $k\geqslant|\operatorname{supp}(\mathbf x)|>n/2$, the sets $x_k+Y$ and $Z$ intersect. Choose $y_k\in Y$ with $z_k=x_k+y_k\in Z$. Deleting $x_k$ leaves the support unchanged, and
$\sigma(Z\setminus\{z_k\})=\sum_{i=1}^{k-1}x_i+\sigma(Y\setminus\{y_k\})$.
The induction hypothesis now gives the required ordering of the remaining elements of $Y$.

For the second assertion, it suffices to choose a $k$-element set $Z$ with the required sum. Start with $\{0,\ldots,k-1\}$. For $j=k-1,k-2,\ldots,0$ in turn, increase $j$ to $j+n-k$ in steps of one. At each step the $k$ integers remain distinct and lie in $[0,n-1]$, while their sum increases by one. Since $k(n-k)\geqslant n-1$, these sums represent every residue modulo $n$.
\end{proof}

When $Z$ is prescribed, the support bound in Corollary~\ref{APP:cor:distinct-sums} is asymptotically sharp even if the terms of the sequence are pairwise distinct.

\begin{proposition}\label{APP:prop:distinct-sums-sharp}
Let $n\geqslant100$, let $p$ be the least prime divisor of $n$ and put $k=\lfloor\rho_p n\rfloor-6$. There exist pairwise distinct elements $x_1,\ldots,x_k\in\mathbb Z_n$ and $k$-element sets $Y,Z\subseteq\mathbb Z_n$ satisfying $\sigma(Z)=\sum_{i=1}^k x_i+\sigma(Y)$ for which no ordering $y_1,\ldots,y_k$ of $Y$ satisfies $\{x_i+y_i:i\in[k]\}=Z$.
\end{proposition}

\begin{proof}
Take $X,Y,Z$ from Proposition~\ref{APO:thm:all-orders} and enumerate $X$ as $x_1,\ldots,x_k$. The charge condition gives the required equality. If an ordering of $Y$ gave the prescribed set $Z$, then $x_i\mapsto y_i$ would be a complete mapping of $(X,Y,Z)$, a contradiction.
\end{proof}

If the set of sums is unrestricted, we conjecture that a smaller support suffices.

\begin{conjecture}\label{APP:conj:distinct-sums}
Let $0<1/n\ll\eps\ll1$ and $1\leqslant k<n$. Let $\mathbf x=(x_1,\ldots,x_k)$ be a sequence in $\mathbb Z_n$ with $|\operatorname{supp}(\mathbf x)|\geqslant(1/2+\eps)n$. For every $k$-element set $Y\subseteq\mathbb Z_n$, there is an ordering $y_1,\ldots,y_k$ of $Y$ such that the sums $x_i+y_i$, $i\in[k]$, are pairwise distinct.
\end{conjecture}

The constant $1/2$ would be best possible uniformly in $n$. Suppose that $4\mid n$ and put $k=n/2$. Let $Y=\{0,2,\ldots,n-2\}\subseteq\mathbb Z_n$ and set $x_i=2(i-1)$ for each $i\in[k]$. Pairwise distinct sums would exhaust $Y$, giving $2\sigma(Y)=\sigma(Y)$, whereas $\sigma(Y)=n/2\neq0$ in $\mathbb Z_n$.

\subsection{A remark on strong complete mappings}\label{APP:subsec:strong}

Evans~\cite{EvansStrongSurvey} asked which finite groups $G$ admit a \emph{strong complete mapping}, that is, a permutation $\phi$ of $G$ such that both $x\mapsto x\phi(x)$ and $x\mapsto x^{-1}\phi(x)$ are permutations of $G$. Evans~\cite{EvansStrong} proved that a finite abelian group admits such a mapping if and only if its Sylow $2$- and $3$-subgroups are each trivial or noncyclic. Akhtar and Gagola~\cite{AkhtarGagola2022} proved that every noncyclic group of order $3^k$ admits a strong complete mapping for some $k$, with the possible exception of one infinite family.

For $G=\mathbb Z_n$, strong complete mappings correspond to solutions of the toroidal $n$-queens problem. Indeed, placing a queen in each cell $(x,\phi(x))$ puts one queen on each diagonal in both directions precisely when the sums $x+\phi(x)$ and the differences $\phi(x)-x$ each run through $\mathbb Z_n$. P\'olya~\cite{Polya1918} proved in 1918 that a solution exists if and only if $\gcd(n,6)=1$. For such $n$, Bowtell and Keevash~\cite{BKQueens} determined the number of solutions up to a factor of $e^{o(n)}$. M\"uyesser and Pokrovskiy~\cite{MP} suggested combining their methods with those of Bowtell and Keevash~\cite{BKQueens} to address Evans' question.

\section*{Declaration of AI use}

In September 2025, as part of a separate project about rainbow matchings, we read the papers of Montgomery~\cite{MontgomeryRBS} and M\"uyesser--Pokrovskiy~\cite{MP}. We first encountered Problems~\ref{MP:prob:all-groups} and~\ref{MP:prob:cyclic} in~\cite{MP}. 

After several rounds of discussion with GPT-5.6 Pro and GPT-6 Astra, an initial proof of Theorem~\ref{FM:thm:main} was produced. We then reviewed the initial proof in detail and rewrote it.

Further discussions led to a direct construction of the cyclic examples, refinements of the coupling arguments, and a robustness argument for passing from perfect fractional matchings to almost-perfect matchings.

The initial proof used the absorber construction of \cite{MP} to obtain formal absorbers. We also simplified the construction of these formal absorbers. We guided the proof toward using robust expanders in common-link graphs. We then proposed selecting partner pairs at random and using two templates to cover the unused pairs, and developed the details of this proposal.

We have take full responsibility for its contents.

\appendix
\section{Proof of Lemma~\ref{G:lem:DeVos}}\label{G:app:DeVos}

We use the terminology of DeVos~\cite[Sections~1.5 and~2]{DeVosCritical}.

For $X\subseteq G$, let $\operatorname{stab}_L(X)=\{g\in G:gX=X\}$ and $\operatorname{stab}_R(X)=\{g\in G:Xg=X\}$. For a subgroup $H\leqslant G$, a set $X$ is left $H$-stable if $HX=X$ and right $H$-stable if $XH=X$. It is \emph{$H$-stable} if both equalities hold. Two subset trios are \emph{similar} if one can be obtained from the other by a sequence of cyclic permutations, inversion $(X,Y,Z)\mapsto(Z^{-1},Y^{-1},X^{-1})$, and shifts $(Xg,g^{-1}Y,Z)$, $(X,Yg,g^{-1}Z)$ or $(g^{-1}X,Y,Zg)$ with $g\in G$. These transformations preserve deficiency and maximality.

For $s\in G$ and an integer $t\geqslant0$, a \emph{basic geometric progression} with ratio $s$ is the set $\{e_G,s,\ldots,s^t\}$. It is nontrivial if it has at least two elements.

A subset trio is a \emph{pure beat relative to} $H<G$ if it is similar to $(H,Y,(G\setminus Y)^{-1})$ with $\operatorname{stab}_L(Y)=H$. A subset trio is a \emph{pure cyclic chord relative to} $H\trianglelefteq G$ if $G/H$ is cyclic of order at least $5$ and it is similar to a subset trio $(X,Y,Z)$ for which there is a generator $S$ of $G/H$ such that $X,Y,Z$ are $H$-stable, the images of $X,Y$ in $G/H$ are nontrivial basic geometric progressions with common ratio $S$, and $Z=(G\setminus XY)^{-1}$ is not contained in a single $H$-coset. In both cases, the deficiency is $|H|$.

A subset trio is an \emph{impure beat relative to} $H<G$ if it is similar to $(X,Y,Z)$ with $\varnothing\neq X\subseteq H$, $H(Y\setminus H)=Y\setminus H$, $Z\setminus H=(G\setminus XY)^{-1}\setminus H$, and $Y\cap H,Z\cap H\neq\varnothing$. A subset trio is an \emph{impure cyclic chord relative to} $H\trianglelefteq G$ if $G/H$ is cyclic of order at least $4$ and it is similar to a subset trio $(X,Y,Z)$ for which there is a generator $S$ of $G/H$ such that $X\cup H$ and $Y\cup H$ are $H$-stable, the images of $X,Y$ in $G/H$ are nontrivial basic geometric progressions with common ratio $S$, and $Z\setminus H=(G\setminus XY)^{-1}\setminus H\neq\varnothing$ with $Z\cap H\neq\varnothing$.

In either impure case, the triple $(X\cap H,Y\cap H,Z\cap H)$ in $H$ is called a \emph{continuation} of the trio in this form. For a nontrivial maximal critical subset trio, its continuation is nontrivial and maximal.

We use the following specialization of DeVos's classification theorem. Since $|G|$ is coprime to $6$, no subgroup of $G$ has a dihedral quotient. Moreover, the exceptional terminal cases (b), (c) and (d) in DeVos's Theorem~2.3 cannot occur: cases (b) and (c) require a subgroup order divisible by $3$ and $2$, respectively, while every group listed in case (d) has even order.

\begin{theorem}[{\cite[Theorem~2.3]{DeVosCritical}}]\label{APP:thm:DeVos-classification}
Let $\Phi$ be a nontrivial maximal critical subset trio in a finite group $G$ with $|G|$ coprime to $6$. Then there exist subgroups $G=G_1>\cdots>G_\ell$ and subset trios $\Phi=\Phi_1,\ldots,\Phi_\ell$ such that $\Phi_i$ is a subset trio in $G_i$ for every $i\in[\ell]$. For every $i<\ell$, the trio $\Phi_i$ is an impure beat or an impure cyclic chord, with continuation $\Phi_{i+1}$.

The terminal trio $\Phi_\ell$ is a pure beat, a pure cyclic chord, or is similar to a subset trio $(X,Y,Z)$ for which there exist a normal subgroup $H$ of $G_\ell$ and subgroups $H_1,H_2,H_3\leqslant G_\ell$ with $H\trianglelefteq H_i$ for every $i\in[3]$, such that $H_1=\operatorname{stab}_L(X)=\operatorname{stab}_R(Z)$, $H_2=\operatorname{stab}_R(X)=\operatorname{stab}_L(Y)$ and $H_3=\operatorname{stab}_R(Y)=\operatorname{stab}_L(Z)$, and
$
|X|=|Y|=2|H_2|,$ $\Delta_{G_\ell}(X,Y,Z)=|H_1|=|H_3|<|H_2|.
$
\end{theorem}

\begin{proof}[\textbf{Proof of Lemma~\ref{G:lem:DeVos}}]
Let $G_i,\Phi_i$ be as in Theorem~\ref{APP:thm:DeVos-classification}. To show that each continuation preserves deficiency, fix $i<\ell$ and put $H=G_{i+1}$. Choose a trio $(X,Y,Z)$ similar to $\Phi_i$ with continuation $\Phi_{i+1}=(X\cap H,Y\cap H,Z\cap H)$. It suffices to show that
$
|X\setminus H|+|Y\setminus H|+|Z\setminus H|
=|G_i|-|H|
$.

If $\Phi_i$ is an impure beat, then $X\subseteq H$ and $H(Y\setminus H)=Y\setminus H$. Thus $XY\setminus H=Y\setminus H$, since $X$ is nonempty and every element of $H$ preserves $Y\setminus H$ under left multiplication. Since $Z\setminus H=(G_i\setminus XY)^{-1}\setminus H$, we obtain
$
|Z\setminus H|=|G_i|-|H|-|Y\setminus H|,
$
as desired.

If $\Phi_i$ is an impure cyclic chord, put $r=[G_i:H]$ and let $a,b$ be the sizes of the images of $X,Y$ in $G_i/H$, respectively. Every nonidentity coset in the product of these images lies entirely in $XY$, since at least one factor is a nonidentity coset and hence is contained in the corresponding set. As $Z\setminus H\neq\varnothing$, this product misses a nonidentity coset. The two progressions have a common generator, so their product has $a+b-1$ cosets, including $H$. Thus $X\setminus H$, $Y\setminus H$ and $Z\setminus H$ consist of $a-1$, $b-1$ and $r-a-b+1$ cosets, respectively, giving the required sum $(r-1)|H|=|G_i|-|H|$.

Induction now gives $\Delta_{G_i}(\Phi_i)=\Delta_G(\Phi)$ for every $i\in[\ell]$.

Now suppose that $\Phi_\ell$ is a pure beat or a pure cyclic chord relative to $H<G_\ell$. Then $\Delta_G(\Phi)=\Delta_{G_\ell}(\Phi_\ell)=|H|$. In the standard form of a pure beat, the first two coordinates are left $H$-stable and the third is right $H$-stable. In a pure cyclic chord, all three coordinates are $H$-stable. Thus each coordinate $U$ in the standard form satisfies $HU=U$ or $UH=U$.

If $HU=U$, then $(xHx^{-1})(xUy)=xUy$ for every $x,y\in G_\ell$. Similarly, if $UH=U$, then $(xUy)(y^{-1}Hy)=xUy$. Since inversion interchanges left and right stability, similarity preserves the property of being a union of left or right cosets of a subgroup conjugate to $H$. Thus the first conclusion holds.

Finally, suppose that $\Phi_\ell$ satisfies the exceptional terminal case of Theorem~\ref{APP:thm:DeVos-classification}. Then $\Phi_\ell$ is similar to a subset trio $(X,Y,Z)$ with subgroups $H_1,H_2\leqslant G_\ell$ satisfying $H_1X=X=XH_2$, $|X|=2|H_2|$ and $\Delta_{G_\ell}(\Phi_\ell)=|H_1|<|H_2|$. By similarity, some coordinate of $\Phi_\ell$, possibly replaced by its inverse, is of the form $U=gXh$ with $g,h\in G_\ell$. Put $K_1=gH_1g^{-1}$ and $K_2=h^{-1}H_2h$. Then
$
K_1U=U=UK_2$, $
|U|=2|K_2|$ and $
\Delta_G(\Phi)=|K_1|<|K_2|
$,
as desired.
\end{proof}
\end{document}